\documentclass{article}

\usepackage{arxiv}

\usepackage[utf8]{inputenc}
\usepackage[T1]{fontenc}

\usepackage{amsmath, amssymb, amsthm}
\usepackage{mathtools}
\usepackage{bm}           %
\usepackage{bbm}          %

\usepackage{graphicx}
\usepackage{booktabs}
\usepackage{caption}
\usepackage{subcaption}
\usepackage{placeins} %
\graphicspath{{./figures/}}

\usepackage{algorithm}
\usepackage{algorithmic}

\usepackage{hyperref}
\usepackage{url}
\usepackage[numbers]{natbib}
\usepackage{doi}

\usepackage{microtype}
\usepackage{nicefrac}
\usepackage{xcolor}

\newtheorem{theorem}{Theorem}[section]
\newtheorem{proposition}[theorem]{Proposition}
\newtheorem{lemma}[theorem]{Lemma}

\theoremstyle{definition}

\theoremstyle{remark}
\newtheorem{remark}[theorem]{Remark}

\newcommand{\R}{\mathbb{R}}

\newcommand{\eps}{\varepsilon}

\newcommand{\dx}{\,\mathrm{d}x}
\newcommand{\dt}{\,\mathrm{d}t}

\newcommand{\Le}{\mathcal{L}_{\eps}}

\newcommand{\J}{\mathcal{J}}
\newcommand{\Jh}{\mathcal{J}_h}
\newcommand{\Ce}{\mathcal{C}^{\varepsilon}}
\newcommand{\Ceh}{\mathcal{C}^{\varepsilon}_h}
\newcommand{\Ces}{\mathcal{C}^{\varepsilon,s}}

\DeclareMathOperator{\proj}{Proj}

\DeclareMathOperator*{\argmin}{argmin}
 \DeclareMathOperator{\prox}{Prox}
  
\def\iden{\mathbb I}

\title{%
  An Efficient Implementation of Linearized ADMM for the Dynamic Schrödinger Bridge Problem
}
\renewcommand{\shorttitle}{Linearized ADMM for the Dynamic Schrödinger Bridge Problem}

\author{%
  Emmanuel Gil Torres \\
  Department of Mathematics  \\
  Purdue University \\
  \texttt{egiltorr@purdue.edu} \And
  Yuan Gao \\
  Department of Mathematics  \\
  Purdue University \\
  \texttt{gao662@purdue.edu} \And
  Rongjie Lai \\
  Department of Mathematics  \\
  Purdue University \\
  \texttt{lairj@purdue.edu} \And
  Xiangxiong Zhang \\
  Department of Mathematics  \\
  Purdue University \\
  \texttt{zhang1966@purdue.edu}
}

\begin{document}
\maketitle

\begin{abstract}
    We implement an efficient numerical algorithm on GPUs for the dynamic formulation of the Schrödinger bridge problem that can be used to solve real three-dimensional problems with applications in structural biology and medical imaging. We extend the proximal method used for optimal transport \cite{papadakis2014optimal} to the dynamic Schr\"{o}dinger bridge problem and its unbalanced variant. Additionally, we mention how to maintain an efficient implementation when the projection to the Fokker--Planck equation becomes more difficult than the projection to the mass conservation equation. The numerical algorithm is stable for small diffusion parameters $\eps$ and can recover the solutions of optimal transport as $\eps \to 0$. Additionally, we mitigate problems when moderate amounts of diffusion are present by using non-uniform grids in time.
\end{abstract}

\keywords{Schr\"{o}dinger bridge \and Entropic optimal transport \and
  Linearized ADMM \and Unbalanced optimal transport }

\section{Introduction}
\label{sec:intro}

The Schr\"{o}dinger bridge (SB) problem was first posed in \cite{schrodinger1931}, and since then the problem has been rediscovered and found to have connections to stochastic control \cite{chen2021stochastic} and optimal transport (OT) \cite{leonard2012schrodinger,cuturi2013sinkhorn}. All of these formulations have provided different interpretations and been used to solve problems in physics \cite{schrodinger1931,brenier2003reconstruction}, biology \cite{schiebinger2019optimal}, imaging \cite{chen2024unbalanced,ecoffet2020morphot,elkin2018glymphvis,koundal2020optimal} and, more recently, generative modeling \cite{pavon2021data, de2021diffusion,shi2023diffusion,chen2022likelihood,song2021score}. In this paper, we will use the dynamic formulation made famous by \cite{benamou2000computational} for OT and then extended to the SB problem in \cite{chen2021stochastic}. Given initial and terminal density profiles, the goal is to find a time-dependent tuple consisting of a density and momentum, $(\rho,m)$, that minimizes the kinetic energy while satisfying the Fokker--Planck equation with a constant diffusion coefficient and drift $v = m/\rho$.

\begin{align} \label{eq:SB}
    \min_{(\rho,m)\in \Ce} \int_0^1\int_{\Omega} \J(\rho,m) \dx \dt.
\end{align}

The admissible set $\Ce$ is defined by
\begin{align}\label{eq:Ce_cont}
    \Ce = \left\{(\rho,m) \;:\; \partial_t \rho + \nabla \cdot m = \eps \Delta \rho, \quad
    \rho(0,\cdot)=\mu, \quad \rho(1,\cdot)=\nu \right\},
\end{align}
and the kinetic energy density $\J$ is given by
\begin{align}
    \J(\rho,m) =
    \begin{cases}
        \begin{array}{c@{\quad}l}
            \dfrac{\|m\|^2}{2\rho} & \rho > 0, \\[6pt]
            0 & (\rho,m)=(0,0), \\[1pt]
            +\infty & \text{otherwise}.
        \end{array}
    \end{cases}
\end{align}

The introduction of diffusion in the constraint adds complications not seen in \cite{papadakis2014optimal,yu2024fast,dahal2026scalable} for the optimal transport setting. The first is that optimizing first leads to a continuous projection formula to the Fokker--Planck equation which does not remain a discrete projection (no longer idempotent) after discretization as detailed in Appendix~\ref{appendix:projection_problem}. For this reason we first discretize and then optimize. Another motivation for this is to leverage the convergence of Linearized Alternating Direction Method of Multipliers (LADMM) in the discrete setting \cite{xu2017accelerated,gao2017first}. The cost function and the Fokker--Planck equation are enforced at the space--time cell centers utilizing a staggered grid. In time, exponential time-differencing (ETD) is used to improve stability on coarse grids. In space, homogeneous Neumann boundary conditions are used to ensure no mass leaves the domain. The second is that the projection formula no longer involves operators that are fully diagonalizable in space and time necessary for the efficient solvers used in \cite{papadakis2014optimal,yu2024fast,dahal2026scalable}, although this can be salvaged through a rank-two update detailed in Section~\ref{sec:sb_method}. Lastly, the addition of diffusion makes the constraint a stiff partial differential equation (PDE) with stringent Courant--Friedrichs--Lewy (CFL) conditions \cite{andreev2017preconditioning} and for large diffusion parameters $\eps$ the time scales near $t=0,1$ become fast and numerically challenging to resolve.
 
Theoretically, as $\eps \to 0$, the Schr\"{o}dinger bridge solutions converge to those of optimal transport \cite{leonard2012schrodinger}. Therefore, if the goal is to approximate OT, it is desirable to solve the Schr\"{o}dinger bridge problem with a small parameter $\varepsilon$. Moreover, it has been found that in applications, such as dynamic contrast-enhanced magnetic resonance imaging (DCE-MRI) \cite{chen2024unbalanced}, introducing diffusion with a small parameter $\varepsilon$ models more realistic glymphatic flows in rat brains. However, the Sinkhorn algorithm is known to have instabilities for small values of $\varepsilon$ due to underflow, although efforts have been taken to mitigate this \cite{schmitzer2019stabilized}. 

In this paper, we examine how to use this formulation to accurately solve the Schr\"{o}dinger bridge problem for small to modest values of $\eps$. Additionally, we solve the problem using LADMM to exploit its convergence theory and a finite-difference discretization to exploit the architecture of GPUs in order to solve the problem in three dimensions.

\subsection{LADMM for dynamic SB}

To solve the discretized version of \eqref{eq:SB}, 
we focus on the linearized version of the alternating direction method of multipliers (ADMM). There are many relations between different first-order methods \cite{gabay1979methodes,gabay1983applications,glowinski1989augmented,esser2009applications,esser2010general}, and the primal--dual hybrid gradient (PDHG) method \cite{chambolle2011first} is a special case of LADMM which holds for this problem. First-order methods for OT, SB, mean field planning (MFP), and mean field games (MFGs) have been used before \cite{andreev2017preconditioning,benamou2015augmented, papadakis2014optimal,dahal2026scalable,briceno2018proximal,achdou2020mean,chizat2018interpolating,xu2017accelerated}; however, they have either only been applied to the OT problem or, when applied to SB, have not provided a GPU implementation for 3D problems or provided a method for the static instead of the dynamic formulation.

We consider the linearly constrained convex problem
\begin{subequations}
\label{eq:primal}
    \begin{align}
    \min_{x\in X, y\in Y} f(x) + g(y) \quad \mathrm{s.t.} \ \mathcal{A}x + \mathcal{B}y = r,
\end{align}
where $X$, $Y$, and $Z$ are finite-dimensional real Hilbert spaces, $\mathcal A:X\to Z$ and $\mathcal B:Y\to Z$ are linear operators, $r\in Z$ is fixed, and $f:X\to\R\cup\{+\infty\}$ and $g:Y\to\R\cup\{+\infty\}$ are proper, convex, and lower semicontinuous functions.
For the discretized version of problem \eqref{eq:SB}, we define the product spaces
\begin{equation}
  X=\R^{N_\rho}\times\prod_{i=1}^d\R^{N_{m,i}},\qquad
  Y=\R^{N_c}\times(\R^{N_c})^d,\qquad Z=Y,
\end{equation}
with the weighted inner products given in \eqref{eq:prelim_grid_inner_products}, where $d$ stands for the dimension of the problem in space and the integers $N_{\rho}, N_{m,i}, N_c$ will be defined explicitly in Section~\ref{sec:grids_operators} and \eqref{eq:prelim_grid_dimensions}. For now, it is just important to note that the space $X$ is a Cartesian product of finite-dimensional spaces that will stand for the staggered grid and $Y$ is the same but for the collocated grid. We identify each product space with the space of stacked column vectors. Thus, $x=(q,b)^T\in X$ will be the density and momentum on the staggered grid and $y=(\rho,m)^T\in Y$ on the collocated grid, with $b=(b_1,\ldots,b_d)^T$ and $m=(m_1,\ldots,m_d)^T$.
The operator $\mathcal A:X\to Y$ interpolates the free staggered variables to cell centers, and $\mathcal B=-\iden_Y$, where $\iden_Y$ is the identity on $Y$. The fixed vector $r\in Y$ incorporates the prescribed boundary values through $\mathcal A x-y=r$. We take
\begin{equation}
  f(x)=\iota_{\Ceh}(x),\qquad g(y)=\Jh(y),
\end{equation}
where $\iota_C$ is the indicator function of a set $C$, equal to zero on $C$ and $+\infty$ elsewhere. The discrete Fokker--Planck constraint set $\Ceh$, kinetic-energy functional $\Jh$, interpolation operator, and boundary contribution are defined in Section~\ref{sec:method}.
\end{subequations}
We use LADMM with penalty parameter $\gamma>0$ and multiplier $z^k\in Z$. Choose
\begin{equation}\label{eq:ladmm_metric}
  G=\tau\iden_X-\gamma\mathcal A^*\mathcal A,
  \qquad \tau>\gamma\|\mathcal A^*\mathcal A\|,
\end{equation}
where $\mathcal A^*$ is the adjoint of $\mathcal A$ with respect to these inner products and $\|\cdot\|$ is the induced operator norm. This choice of $G$ is symmetric positive definite; therefore, we write $\|w\|_G^2=\langle w,Gw\rangle_X$. The multiplier sign convention agrees with the updates in Section~\ref{sec:method}. Since $\mathcal A$ interpolates by averaging adjacent staggered values, $\|\mathcal A\|\leq 1$ for the uniform-grid discretization used here. Thus, $\tau>\gamma$ is sufficient for \eqref{eq:ladmm_metric}, independent of grid resolution. More general symmetric positive-definite operators $G$ can be used in the LADMM framework. The choice \eqref{eq:ladmm_metric} cancels the $\mathcal A^*\mathcal A$ contribution to the quadratic term in the $x$-subproblem, simplifying its solution as detailed in Section~\ref{sec:method}. Lastly, notice that since $\mathcal B = -\iden_Y$ for our problem, this algorithm is equivalent to PDHG \cite{chambolle2011first} and we only have to obtain proximal operators for $f$ and $g$.
\begin{algorithm}[htbp]
\caption{LADMM for \eqref{eq:primal}, with $G$ given by \eqref{eq:ladmm_metric}.}
\label{alg-ADMM}
\begin{algorithmic}[1]
    \STATE $\displaystyle x^{k+1}=\argmin_{x\in X}\Bigl\{
      f(x)-\langle\mathcal A x,z^k\rangle_Z
      +\tfrac{\gamma}{2}\|\mathcal A x+\mathcal B y^k-r\|_Z^2
      +\tfrac12\|x-x^k\|_G^2\Bigr\}$
    \STATE $\displaystyle y^{k+1} = \argmin_{y\in Y}\left\{g(y)-\langle\mathcal B y,z^k\rangle_Z+\frac{\gamma}{2}\|\mathcal A x^{k+1}+\mathcal B y-r\|_Z^2\right\}$
    \STATE $z^{k+1}=z^k-\gamma\left(\mathcal A x^{k+1}+\mathcal B y^{k+1}-r\right)$
\end{algorithmic}
\end{algorithm}

\subsection{Previous work}

A brief history of the Schr\"{o}dinger bridge problem and the different lenses from which it has been approached was highlighted in the previous subsection. Furthermore, its connections to optimal transport and stochastic control have also been studied. For more information on these topics, we refer to \cite{leonard2013survey,chen2021stochastic,gentil2017analogy}. We will now focus on the different ways the Schr\"{o}dinger bridge and OT problems have been solved in the literature. Since OT and SB are special cases of the MFP problem we will also touch on algorithms for MFP and its relaxed variant MFGs.

First we will cover other works that also used first-order methods for similar or related problems. When the dynamic formulation for OT was first discovered \cite{benamou2000computational}, ADMM was used on the dual problem of \eqref{eq:bb_preliminaries}. Periodic boundary conditions were used along with a collocated grid where the density and momentum live at the same points. Later, \cite{andreev2017preconditioning, benamou2015augmented} also used ALG2 for MFGs with and without diffusion with a finite element discretization and Neumann boundary conditions. The Schr\"{o}dinger bridge and OT problems can be posed as special cases of MFGs with and without diffusion, respectively. For OT, \cite{papadakis2014optimal} also used ADMM and Douglas-Rachford  Splitting \cite{lions1979splitting} to solve a finite-difference discretization of the problem. LADMM was also used to solve the OT problem in the context of distributed learning \cite{dahal2026scalable}. However, \cite{papadakis2014optimal,benamou2015augmented,dahal2026scalable} do not solve the problem with diffusion, and \cite{andreev2017preconditioning} uses preconditioned conjugate gradient rather than solving the linear system directly.

In this paper, we will use a similar approach as in \cite{papadakis2014optimal} to solve the dynamic formulation of the regularized problem (SB) via the related method LADMM. In the line of first-order methods, the proximal-gradient method has also been applied to the more general MFG and MFP problems in \cite{yu2023computational,yu2024fast}. After Schr\"{o}dinger came up with his problem, \cite{fortet1940resolution} came up with the first proof of existence and uniqueness of solutions through an iterative algorithm. Independently, \cite{deming1940least} came up with the same algorithm in the discrete setting, where it got the name Iterative Proportional Fitting (IPF), albeit without a convergence proof. A special case of this algorithm when applied to the matrix scaling problem was proposed by \cite{sinkhorn1964relationship}. Later on, \cite{cuturi2013sinkhorn} brought this work into the optimal transport community as a means to calculate the OT problem with entropic regularization, which is equivalent to the static formulation of the Schr\"{o}dinger bridge problem. In its standard implementation, the Sinkhorn algorithm encounters numerical instability and slow convergence as $\eps$ decreases. Log-domain stabilization and $\eps$-scaling have been developed to mitigate these difficulties \cite{schmitzer2019stabilized}. Later, \cite{chen2016entropic} provided a proof that the Fortet--IPF--Sinkhorn algorithm is contractive in the Hilbert metric, thus providing a convergence proof. For a more thorough review and history of Fortet--IPF--Sinkhorn algorithms, we refer the reader to \cite{idel2016review}.

The work in \cite{chen2021stochastic} also showed two different ways to form the dynamic SB problem. In this paper, we use one method where the entropic regularization makes its way into the constraint and turns the continuity equation into the Fokker--Planck equation. The Laplacian on the right-hand side of \eqref{eq:Ce_cont} adds the spreading of mass by Brownian motion. However, the alternate formulation shown by \cite{chen2021stochastic} keeps the continuity equation intact and adds the Fisher information functional to the objective function instead. This formulation proved useful for \cite{li2018computations}, where the regularization provided by the Fisher information functional allowed them to use the second-order proximal Newton-type methods \cite{lee2012proximal}. This provided faster convergence rates than the first-order methods in \cite{papadakis2014optimal}, at the cost of an algorithm that is global, has a higher cost per iteration (it has to solve a quadratic programming problem as a subproblem), and is not as GPU friendly.

The extension of the OT problem to its unbalanced variant, where mass is allowed to be created and destroyed, was introduced in \cite{chizat2018interpolating,chizat2018unbalanced,chizat2022trajectory}. This led to the introduction of the Wasserstein--Fisher--Rao distance and, just like OT, the problem has a static and dynamic formulation which are rigorously connected. ADMM was also used to solve the dynamic formulation of this problem in \cite{chizat2018interpolating}; however, they needed to pay the cost of increasing the size of the optimization variables. The unbalanced OT problem was also solved in \cite{lee2021generalized} for the generalized $W_p$ distance. Moreover, none of these problems had diffusion. In \cite{chizat2018scaling}, a generalized Sinkhorn algorithm was provided for unbalanced OT problems; however, it is not clear if this is equivalent to the dynamic formulation of the unbalanced SB problem as it is in the balanced case. For example, \cite{baradat2025regularized} finds a connection for a specific class of source functions that the unbalanced SB problem is equivalent to the static formulation with a prior of branched Brownian motion instead of the vanilla Brownian motion as in balanced SB. This class of sources does not apply to the sources used in this paper.

\noindent\textbf{Contributions.}\quad
We provide an efficient GPU implementation to solve the dynamic formulation of the Schr\"{o}dinger bridge problem with Neumann boundary conditions in four-dimensional space--time for real applications such as DCE-MRI data of rat brains \cite{chen2024unbalanced} and the evolution of protein folding chambers found in archaea \cite{zhang2010mechanism}. This is done by extending the proximal approach (LADMM) of \cite{papadakis2014optimal} to the Schrödinger bridge problem by using ETD in time to improve stability on coarse temporal grids for flows more dominated by diffusion (larger $\eps$). On uniform grids, the projection to the discrete Fokker--Planck equation reduces to spatial and temporal discrete cosine transforms (DCTs) with the addition of a rank-two correction, which is absent in the OT problem. The discretization also recovers the discretization of the OT problem as $\varepsilon \to 0$. To attempt to improve accuracy for cases with a larger $\eps$, we implement a non-uniform grid in time clustered around the endpoints; the projection then involves a DCT in space followed by a tridiagonal solve. Lastly, the algorithm is extended to handle the unbalanced case to allow for mass creation and destruction. When diffusion is present the connection between the dynamic formulation and the static formulation is not clear for an arbitrary source and hence there may not be an equivalent Sinkhorn--IPF type algorithm for this problem.

\noindent\textbf{Paper organization.}\quad
The remainder of the paper is organized as follows.
Section~\ref{sec:preliminaries} provides preliminary material on notation, convex optimization, optimal transport and the Schrödinger bridge problem.
Section~\ref{sec:method} presents our method. Section~\ref{sec:extensions} reports extensions to the unbalanced SB problem and how to deal with larger $\eps$ values with non-uniform grids.
Section~\ref{sec:experiments} reports numerical experiments involving grid convergence tests in 1D and 2D and real 3D problems found in medical imaging and structural biology applications.
Section~\ref{sec:conclusion} concludes.

\section{Preliminaries}
\label{sec:preliminaries}

\subsection{Notation and convex analysis}
\label{sec:notation_convex}

 Let $\iden_X$ denote the identity operator on a space $X$, and let $I_n$ denote the $n\times n$ identity matrix. We omit the space or dimension when it is clear from the context. For a real matrix $A$, $A^T$ denotes its transpose and $A^\dagger$ its Euclidean Moore--Penrose pseudoinverse. We use $\|\cdot\|_2$ for the Euclidean norm of a vector and the induced spectral norm of a matrix. Products of finite-dimensional spaces are identified with vectors by stacking their components. Superscripts $k$ index optimization iterations. Subscripts index the grid: $i$ indexes spatial directions (or, in one spatial dimension, spatial grid points), $j$ indexes temporal grid points, and $\ell$ indexes vectorized spatial cells, space--time cells, and spatial frequencies, with ranges specified when the grids and transforms are introduced.

\paragraph{Inner products and adjoints:}
Let $X$ and $Y$ be finite-dimensional real Hilbert spaces. In coordinates, we equip them with inner products
\begin{equation}\label{eq:weighted_inner_products}
  \langle x,\tilde x\rangle_X=x^TW_X\tilde x,
  \qquad
  \langle y,\tilde y\rangle_Y=y^TW_Y\tilde y,
\end{equation}
where $W_X$ and $W_Y$ are positive diagonal matrices. The induced norm is $\|x\|_X=\sqrt{\langle x,x\rangle_X}$. The weights associated with the discrete variables are specified with their grids. In particular, $W_X=I$ gives the Euclidean inner product. For a linear operator $\mathcal A:X\to Y$, its adjoint $\mathcal A^*:Y\to X$ is defined by
\begin{equation}\label{eq:weighted_adjoint}
  \langle\mathcal A x,y\rangle_Y=\langle x,\mathcal A^*y\rangle_X
  \quad\text{for all }x\in X,\ y\in Y.
\end{equation}
If $A$ is the matrix representing $\mathcal A$, the matrix representing $\mathcal A^*$ is $W_X^{-1}A^TW_Y$. Thus, the adjoint agrees with the transpose when $W_X=\omega I$ and $W_Y=\omega I$ for the same $\omega>0$. For a self-adjoint positive definite operator $G:X\to X$, we write $\|x\|_G^2=\langle x,Gx\rangle_X$.

\paragraph{Convex functions and proximal operators:}
 For an extended-valued function $f:X\to\R\cup\{+\infty\}$, let $\operatorname{dom}f=\{x\in X:f(x)<+\infty\}$. The function is proper if its domain is nonempty, and closed if its epigraph is closed, equivalently if it is lower semicontinuous. Unless stated otherwise, the functions in the optimization formulations are proper, closed, and convex.
For $\alpha>0$, define
\begin{equation}\label{eq:prox_definition}
  \prox_f^\alpha(x)=\argmin_{v\in X}
  \left\{f(v)+\frac{1}{2\alpha}\|v-x\|_X^2\right\}.
\end{equation}
The minimizer is unique and $\alpha$ is the proximal step size.

For a nonempty closed convex set $C\subset X$, its indicator function and orthogonal projection are
\begin{equation}\label{eq:indicator_projection}
  \iota_C(x)=\begin{cases}0,&x\in C,\\+\infty,&x\notin C,\end{cases}
  \qquad
  \proj_C(x)=\argmin_{v\in C}\frac12\|v-x\|_X^2.
\end{equation}
The function $\iota_C$ is proper, closed, and convex, and $\prox_{\iota_C}^\alpha=\proj_C$ for every $\alpha>0$. All proximal operators and projections below use the inner product of their domain space. These standard convex-analysis facts and more details can be found in \cite{beck2017first}.

\subsection{Space--time grids and discrete operators}
\label{sec:grids_operators}
\label{sec-notation-3D}
We consider uniform grids on $\Omega=[0,1]^d$ and the time interval $[0,1]$. It is important to note that we will have two different grids: one which is staggered, and a second which is collocated in time and space. This set-up was also used in \cite{yu2024fast,papadakis2014optimal}. We first define the one-dimensional matrices, then use vectorization to construct the operators for $d=2$. The construction extends to higher dimensions as well. Prescribed boundary values are excluded from the unknowns. 

\begin{figure}[tbp]
 \centering
 \includegraphics[width=0.6\textwidth]{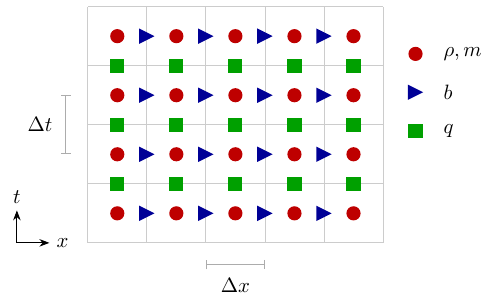}
 \caption{Staggered space--time grid for $d=1$, with space horizontal and time vertical. Red circles represent the collocated density and momentum $(\rho,m)$, green squares the staggered density $q$, and blue triangles the staggered momentum $b$. The prescribed endpoint densities and zero boundary fluxes are not shown.}
 \label{fig:staggered_grid_prelim}
\end{figure}

\paragraph{Notation for one spatial dimension:}
Let $n_x,n_t$ be the numbers of spatial cells and temporal intervals, and set $\Delta x=1/n_x$ and $\Delta t=1/n_t$. The spatial nodes and cell centers are
\[
 x_i=i\Delta x\quad(0\leq i\leq n_x),\qquad
 x_{i+1/2}=(i+\tfrac12)\Delta x\quad(0\leq i<n_x).
\]
Similarly, $t_j=j\Delta t$ for $0\leq j\leq n_t$ and $t_{j+1/2}=(j+\tfrac12)\Delta t$ for $0\leq j<n_t$ denote the temporal nodes and midpoints. The collocated density and momentum $(\rho,m)$ are located at $(x_{i+1/2},t_{j+1/2})$. The staggered density $q$ is located at $(x_{i+1/2},t_j)$ for $1\leq j<n_t$, and the staggered momentum $b$ at $(x_i,t_{j+1/2})$ for $1\leq i<n_x$. Please refer to Figure~\ref{fig:staggered_grid_prelim} to visualize the grid. The endpoint densities are prescribed by spatial cell averages $\mu,\nu\in\R^{n_x}$, and the boundary momentum is zero.

We stack the columns of each array, so that the spatial index runs fastest. Thus,
\begin{equation}\label{eq:prelim_1d_spaces}
 \begin{aligned}
 q&\in\R^{n_x(n_t-1)}\cong\R^{n_x\times(n_t-1)},\\
 b&\in\R^{(n_x-1)n_t}\cong\R^{(n_x-1)\times n_t},\\
 \rho,m&\in\R^{n_xn_t}\cong\R^{n_x\times n_t}.
 \end{aligned}
\end{equation}
For $n\geq2$ and $h>0$, define
\begin{equation}\label{eq:prelim_1d_matrices}
 D(n,h)=\frac1h
 \begin{pmatrix}
  1 & & & \\
  -1 & 1 & & \\
   & \ddots & \ddots & \\
   & & -1 & 1 \\
   & & & -1
 \end{pmatrix},
 \qquad
 A(n)=\frac12
 \begin{pmatrix}
  1 & & & \\
  1 & 1 & & \\
   & \ddots & \ddots & \\
   & & 1 & 1 \\
   & & & 1
 \end{pmatrix}.
\end{equation}
Both matrices have size $n\times(n-1)$ and the unspecified entries are zero. The matrix $D(n,h)$ takes differences of adjacent nodal values and will result in centered differencing on the staggered grid. Meanwhile, $A(n)$ is a simple interpolation that takes their averages, with zero values at the two boundary nodes. We write
\[
 D_x=D(n_x,\Delta x),\qquad D_t=D(n_t,\Delta t),\qquad
 A_x=A(n_x),\qquad A_t=A(n_t).
\]
In space, $D_x$ is the face-to-cell divergence and $-D_x^T$ is the cell-to-face gradient. The matrix $K_x=D_xD_x^T$ is the negative discrete Neumann Laplacian. In time, $D_t$ and $A_t$ act on the free density values; the contributions from the initial and terminal conditions $\mu$ and $\nu$ are included separately.

\paragraph{Notation for multiple spatial dimensions:}
For $d=2$, let $n_1,n_2$ be the numbers of cells in each direction, $h_i=1/n_i$, and $N_x=n_1n_2$. For an array $U\in\R^{n_1\times n_2}$, let $u=\operatorname{vec}(U)\in\R^{N_x}$ denote its column-wise vectorization. Recall that
\begin{equation}\label{eq:prelim_vec}
 (P\otimes Q)\operatorname{vec}(U)=\operatorname{vec}(QUP^T),
 \qquad P\in\R^{p\times n_2},\quad Q\in\R^{s\times n_1}.
\end{equation}
At a fixed temporal midpoint, the staggered momentum components are represented by arrays
\[
 B_1\in\R^{(n_1-1)\times n_2},\qquad B_2\in\R^{n_1\times(n_2-1)}.
\]
The component $B_i$ lies on interior faces normal to direction $i$ and at cell centers in the other direction. Set $D_i=D(n_i,h_i)$ and $A_i=A(n_i)$. Their spatial extensions are
\begin{equation}\label{eq:prelim_2d_operators}
 \begin{aligned}
 \mathcal D_1&=I_{n_2}\otimes D_1,& \mathcal D_2&=D_2\otimes I_{n_1},\\
 \mathcal A_1&=I_{n_2}\otimes A_1,& \mathcal A_2&=A_2\otimes I_{n_1}.
 \end{aligned}
\end{equation}
The operators with subscript one map $\R^{(n_1-1)n_2}$ to $\R^{N_x}$, and those with subscript two map $\R^{n_1(n_2-1)}$ to $\R^{N_x}$. In particular,
\[
 \begin{aligned}
 \mathcal D_1\operatorname{vec}(B_1)+\mathcal D_2\operatorname{vec}(B_2)
   &=\operatorname{vec}(D_1B_1+B_2D_2^T),\\
 \mathcal A_1\operatorname{vec}(B_1)&=\operatorname{vec}(A_1B_1),\\
 \mathcal A_2\operatorname{vec}(B_2)&=\operatorname{vec}(B_2A_2^T).
 \end{aligned}
\]
The first expression is the spatial divergence; the remaining two interpolate momentum to cell centers. The negative discrete Neumann Laplacian is
\begin{equation}\label{eq:prelim_spatial_laplacian}
 K_x=\sum_{i=1}^2\mathcal D_i\mathcal D_i^T
     =I_{n_2}\otimes(D_1D_1^T)+(D_2D_2^T)\otimes I_{n_1}.
\end{equation}
For general $d$, let $N_x=\prod_{i=1}^d n_i$ and $h_i=1/n_i$. The operators $\mathcal D_i$ and $\mathcal A_i$ are defined by inserting $D_i$ and $A_i$ in the corresponding tensor factor, with identity matrices in the other factors. The factors are ordered from direction $d$ to direction $1$, so the first spatial index runs fastest. Then $K_x=\sum_{i=1}^d\mathcal D_i\mathcal D_i^T$. For $d=1$, $n_1=n_x$, $h_1=\Delta x$, $\mathcal D_1=D_x$, and $\mathcal A_1=A_x$. Please refer to \cite{liu2023simple} for more details on the multidimensional set-up and how to implement it.

\paragraph{Space--time spaces and operators:}
We stack spatial vectors in increasing temporal order and group momentum components by direction. Write
\begin{equation}\label{eq:prelim_grid_dimensions}
 \begin{aligned}
 N_\rho&=(n_t-1)N_x,&
 N_{m,i}&=n_t(n_i-1)\prod_{i'\ne i}n_{i'},\\
 N_c&=n_tN_x,& N_s&=N_\rho+\sum_{i=1}^dN_{m,i}.
 \end{aligned}
\end{equation}
Here $N_\rho$ counts density values, $N_{m,i}$ counts momentum values in direction $i$, $N_c$ counts space--time cells, and $N_s$ is the total number of staggered scalar unknowns. Define
\begin{equation}\label{eq:prelim_spaces}
 \begin{aligned}
 X&=\R^{N_\rho}\times\prod_{i=1}^d\R^{N_{m,i}}\cong\R^{N_s},&x&=(q,b_1,\ldots,b_d)^T,\\
 Y&=\R^{N_c}\times(\R^{N_c})^d\cong\R^{(d+1)N_c},&y&=(\rho,m_1,\ldots,m_d)^T.
 \end{aligned}
\end{equation}
That is, we identify $X$ and $Y$ with $\R^{N_s}$ and $\R^{(d+1)N_c}$ by stacking the components, so that $x$ and $y$ are column vectors and linear operators on these spaces are matrices. We also write $x=(q,b)^T$ and $y=(\rho,m)^T$, where $b=(b_1,\ldots,b_d)^T$ and $m=(m_1,\ldots,m_d)^T$ are stacked in the same way. The linear space--time divergence $\mathcal L:X\to\R^{N_c}$ and interpolation $\mathcal A:X\to Y$ are then the block matrices
\begin{equation}\label{eq:prelim_spacetime_operators}
 \begin{aligned}
 \mathcal L&=\bigl[\,D_t\otimes I_{N_x}\quad
 I_{n_t}\otimes\mathcal D_1\quad\cdots\quad I_{n_t}\otimes\mathcal D_d\,\bigr],\\
 \mathcal A&=\operatorname{diag}\bigl(A_t\otimes I_{N_x},
 I_{n_t}\otimes\mathcal A_1,\ldots,I_{n_t}\otimes\mathcal A_d\bigr).
 \end{aligned}
\end{equation}
Here $\operatorname{diag}$ denotes a block diagonal matrix, including rectangular blocks. Thus $\mathcal L\in\R^{N_c\times N_s}$ and $\mathcal A\in\R^{(d+1)N_c\times N_s}$, with column blocks ordered as the components of $x$ and, for $\mathcal A$, row blocks ordered as the components of $y$. Let $\mu,\nu\in\R^{N_x}$ be the vectorized spatial cell averages of the endpoint densities, and let $e_j$ denote the $j$th canonical basis vector of $\R^{n_t}$. Including the endpoint values, the discrete time derivative is
\begin{equation}\label{eq:prelim_endpoint_terms}
 (D_t\otimes I_{N_x})q
       +\frac1{\Delta t}(e_{n_t}\otimes\nu-e_1\otimes\mu).
\end{equation}
Consequently, the discrete continuity equation and interpolation relation are
\begin{equation}\label{eq:prelim_affine_relations}
 \mathcal Lx=\frac1{\Delta t}(e_1\otimes\mu-e_{n_t}\otimes\nu),
 \qquad \mathcal Ax-y=r,
\end{equation}
where $r\in Y$ has density block $-\tfrac12(e_1\otimes\mu+e_{n_t}\otimes\nu)$ and zero momentum blocks. The time discretization of the diffusive constraint is specified in Section~\ref{sec:method}.

\paragraph{Quadrature and inner products:}
Let $\Delta V=\prod_{i=1}^d h_i$ and $\omega=\Delta t\,\Delta V$. The discrete spaces carry the inner products
\begin{equation}\label{eq:prelim_grid_inner_products}
 \begin{aligned}
 \langle x,x'\rangle_X
 &=\omega\,x^Tx'
  =\Delta t\,\Delta V\left(q^Tq'+\sum_{i=1}^d b_i^Tb_i'\right),\\
 \langle y,y'\rangle_Y
 &=\omega\,y^Ty'
  =\Delta t\,\Delta V\left(\rho^T\rho'+\sum_{i=1}^d m_i^Tm_i'\right).
 \end{aligned}
\end{equation}
The induced norms are
\[
 \begin{aligned}
 \|x\|_X^2
 &=\Delta t\,\Delta V\left(\|q\|_2^2+\sum_{i=1}^d\|b_i\|_2^2\right)
  =\omega\|x\|_2^2,\\
 \|y\|_Y^2
 &=\Delta t\,\Delta V\left(\|\rho\|_2^2+\sum_{i=1}^d\|m_i\|_2^2\right)
  =\omega\|y\|_2^2.
 \end{aligned}
\]
Here $\|\cdot\|_2$ denotes the Euclidean norm in the dimension of its argument: $q\in\R^{N_\rho}$, $b_i\in\R^{N_{m,i}}$, and $\rho,m_i\in\R^{N_c}$. For $x$ and $y$, it denotes the Euclidean norm of the stacked vector. We retain the subscripts $X$ and $Y$ for the quadrature-weighted norms.
Scalar space--time fields use the same weight $\omega$, and spatial fields at a fixed time use $\Delta V$. These weights give quadrature approximations to the corresponding integral inner products. Since the same scalar weight occurs in the domain and range, the adjoints of $\mathcal L$ and $\mathcal A$ are represented by their transposes.

For a collocated cell $\ell$, let $m_\ell=((m_1)_\ell,\ldots,(m_d)_\ell)\in\R^d$. The corresponding quadrature approximation of the kinetic action is
\begin{equation}\label{eq:prelim_discrete_action}
 \mathcal J_h(\rho,m)=\sum_{\ell=1}^{N_c}\omega_\ell\mathcal J(\rho_\ell,m_\ell),
 \qquad \omega_\ell=\omega.
\end{equation}
Thus the cost is evaluated on the collocated variables, while the continuity constraint acts on the staggered variables. The common factor $\omega$ cancels from a proximal minimization when both the objective and the squared norm use these quadrature weights.

For a non-uniform temporal grid $0=t_0<\cdots<t_{n_t}=1$, set $\Delta t_j=t_j-t_{j-1}$ for $j=1,\ldots,n_t$. Interval-centered fields have weights $\Delta V\Delta t_j$, and the density at an interior time node has weight $\Delta V(\Delta t_j+\Delta t_{j+1})/2$. The cell weights $\omega_\ell$ in \eqref{eq:prelim_discrete_action} change accordingly and the adjoints then follow from \eqref{eq:weighted_adjoint}.

\paragraph{Spatial and temporal cosine transforms:}
Let $T_n\in\R^{n\times n}$ be the orthogonal discrete cosine transform of type II,
\begin{equation}\label{eq:prelim_dct}
 (T_n)_{\ell i}=c_\ell\cos\left(\frac{\pi(\ell-1)(i-\tfrac12)}{n}\right),
 \quad c_1=\frac1{\sqrt n},\quad c_\ell=\sqrt{\frac2n}\ (\ell>1),
 \quad 1\leq\ell,i\leq n.
\end{equation}
Then $T_n^{-1}=T_n^T$, and
\begin{equation}\label{eq:prelim_dct_spectrum}
 D(n,h)D(n,h)^T=T_n^T\Lambda(n,h)T_n,
 \qquad \Lambda(n,h)_{\ell\ell}=\frac4{h^2}\sin^2\left(\frac{\pi(\ell-1)}{2n}\right).
\end{equation}
For $d=1$, write $T_x=T_{n_x}$ and $\Lambda_x=\Lambda(n_x,\Delta x)$. For $d=2$, define
\[
 T_x=T_{n_2}\otimes T_{n_1},\qquad
 T_x\operatorname{vec}(U)=\operatorname{vec}(T_{n_1}UT_{n_2}^T).
\]
It follows from \eqref{eq:prelim_spatial_laplacian} that
\begin{equation}\label{eq:prelim_dct_spacetime}
 K_x=T_x^T\Lambda_xT_x,\qquad
 \Lambda_x=I_{n_2}\otimes\Lambda(n_1,h_1)+\Lambda(n_2,h_2)\otimes I_{n_1}.
\end{equation}
The same construction gives $T_x=T_{n_d}\otimes\cdots\otimes T_{n_1}$ in dimension $d$. Let $\lambda_\ell$ denote the $\ell$th diagonal entry of $\Lambda_x$, for $1\leq\ell\leq N_x$. In two dimensions, the frequency pair $(\ell_1,\ell_2)$, with $1\leq\ell_i\leq n_i$, corresponds to $\ell=\ell_1+n_1(\ell_2-1)$, and
\[
 \lambda_\ell=\frac4{h_1^2}\sin^2\left(\frac{\pi(\ell_1-1)}{2n_1}\right)
             +\frac4{h_2^2}\sin^2\left(\frac{\pi(\ell_2-1)}{2n_2}\right).
\]
In particular, $\lambda_1=0$ corresponds to the constant spatial mode.

We reserve hats for the spatial transform: $\hat u=T_xu$, with inverse $u=T_x^T\hat u$. For a sequence of $n$ spatial fields, this means $\hat u=(I_n\otimes T_x)u$. The temporal vector at spatial frequency $\ell$ is denoted by $\hat u_\ell\in\R^n$, with entries $\hat u_{\ell,j}$. Thus $n=n_t$ for collocated fields and $n=n_t-1$ for the free density $q$.

For the uniform temporal grid, let $T_t=T_{n_t}$ and $K_t=D_tD_t^T$. Then
\begin{equation}\label{eq:prelim_temporal_dct}
 K_t=T_t^T\Lambda_tT_t,\qquad \Lambda_t=\Lambda(n_t,\Delta t).
\end{equation}
This transform acts on vectors indexed by the $n_t$ temporal intervals. We write their temporal transform explicitly as $T_t\hat u_\ell$; therefore, the full space--time transform is $T_t\otimes T_x$. The spatial and temporal transforms are kept separate because the spatial diagonalization also applies when the temporal grid or constraint changes. The cosine transforms above diagonalize the discrete Laplacians with Neumann boundary conditions.

\subsection{Dynamic optimal transport and Schr\"odinger bridges}
\label{sec:ot_sb_preliminaries}

Let $\Omega=[0,1]^d$, and let $\mu,\nu$ be nonnegative probability densities on $\Omega$, so that
$\int_\Omega\mu\dx=\int_\Omega\nu\dx=1$.
We consider density and momentum fields $\rho:[0,1]\times\Omega\to[0,\infty)$ and
$m:[0,1]\times\Omega\to\R^d$, with prescribed endpoint densities $\mu$ and $\nu$.
The kinetic energy density $\J$ defined in the introduction is the lower semicontinuous convex extension of $\|m\|^2/(2\rho)$. In particular, finite action requires $m=0$ wherever $\rho=0$, up to sets of measure zero.

The Benamou--Brenier formulation of quadratic optimal transport is
\begin{equation}\label{eq:bb_preliminaries}
  \frac12 W_2^2(\mu,\nu)
  =\inf_{\rho,m}\left\{
    \int_0^1\int_\Omega\J(\rho,m)\dx\dt:
    \partial_t\rho+\nabla\cdot m=0,\quad
    \rho(0)=\mu,\quad\rho(1)=\nu
  \right\},
\end{equation}
where $W_2$ denotes the quadratic Wasserstein distance and the continuity equation is understood weakly \cite{benamou2000computational}.
The velocity is $v=m/\rho$ where $\rho>0$. The formulation in density and momentum makes the objective convex and the constraints affine.

For $\eps>0$, replacing the continuity equation by the Fokker--Planck constraint in \eqref{eq:Ce_cont} gives the dynamic SB problem \eqref{eq:SB} \cite{chen2021stochastic,leonard2013survey}.
Here $m=\rho v$ is the drift momentum, whereas the total probability flux is
\begin{equation}\label{eq:current_flux}
  F=m-\eps\nabla\rho,\qquad
  \partial_t\rho+\nabla\cdot F=0.
\end{equation}
Thus the no-flux condition is $F\cdot\mathbf n=0$, which ensures conservation of total mass.
The boundary conditions used in our discretization, $m\cdot\mathbf n=0$ and $\nabla\rho\cdot\mathbf n=0$, imply this condition.
The diffusion convention throughout this paper is $\eps\Delta\rho$; in the interior, this corresponds to Brownian motion of amplitude $\sqrt{2\eps}$ in the stochastic control formulation \cite{chen2016relation}.

\paragraph{Schr\"odinger potentials and Sinkhorn:}
Let $\mathcal H_t=e^{\eps t\Delta_N}$ be the heat semigroup on $\Omega$ with homogeneous Neumann boundary conditions. That is, $u(t)=\mathcal H_tf$ solves the heat equation $\partial_tu=\eps\Delta u$ in $\Omega$ with $\nabla u\cdot\mathbf n=0$ on $\partial\Omega$ and $u(0)=f$. It is given by a symmetric positive kernel, $(\mathcal H_tf)(x)=\int_\Omega k_{\eps,t}(x,y)f(y)\,\mathrm dy$ \cite{davies1989heat}, and we write $k_\eps=k_{\eps,1}$ for its time-one kernel. The equivalent static SB problem minimizes $2\eps\operatorname{KL}(\pi\mid k_\eps\,\mathrm dx\,\mathrm dy)$ over couplings $\pi$ with marginals $\mu$ and $\nu$, where $\operatorname{KL}$ denotes relative entropy. For smooth positive endpoint densities, the optimal coupling has the factorization
\begin{equation}\label{eq:sb_dual_coupling}
 \pi^*(x,y)=\chi_0(x)\,k_\eps(x,y)\,\psi_1(y).
\end{equation}
Here $\chi_0,\psi_1$ are the positive multiplicative Schr\"odinger potentials computed by Sinkhorn's alternating marginal normalization; $2\eps\log\chi_0$ and $2\eps\log\psi_1$ are the corresponding additive dual potentials \cite{cuturi2013sinkhorn,leonard2013survey}. The marginal conditions are $\chi_0\mathcal H_1\psi_1=\mu$ and $\psi_1\mathcal H_1\chi_0=\nu$, with products understood pointwise. Define their forward and backward heat evolutions by
\begin{equation}\label{eq:sb_heat_potentials}
 \chi_t=\mathcal H_t\chi_0,
 \qquad \psi_t=\mathcal H_{1-t}\psi_1.
\end{equation}
The bridge density, drift velocity, and current velocity are then recovered as
\begin{equation}\label{eq:sb_potential_recovery}
 \rho(t)=\chi_t\psi_t,
 \qquad v(t)=2\eps\nabla\log\psi_t,
 \qquad \frac{F(t)}{\rho(t)}=\eps\nabla\log\frac{\psi_t}{\chi_t}.
\end{equation}
In particular, $m=2\eps\chi_t\nabla\psi_t$. These formulas use the diffusion convention $\eps\Delta\rho$ and the heat kernel associated with the spatial boundary conditions \cite[Sections~2--4]{leonard2013survey}.

\paragraph{Connection with optimal transport:}
The connection with OT can also be expressed through the Fisher information functional.
Define the entropy and Fisher information functionals by
\begin{equation}\label{eq:entropy_fisher}
  \operatorname{Ent}(\rho)=\int_\Omega\rho\log\rho\dx,
  \qquad
  \mathcal I(\rho)=\int_\Omega\frac{\|\nabla\rho\|^2}{\rho}\dx.
\end{equation}
For smooth positive densities and fluxes satisfying \eqref{eq:current_flux} and $F\cdot\mathbf n=0$, integration by parts gives
$\frac{\mathrm d}{\mathrm dt}\operatorname{Ent}(\rho)=\int_\Omega F\cdot\nabla\log\rho\dx$.
Substituting $m=F+\eps\nabla\rho$ into the action therefore yields
\begin{equation}\label{eq:fisher_action_identity}
\begin{aligned}
  \int_0^1\int_\Omega\frac{\|m\|^2}{2\rho}\dx\dt
  ={}&\int_0^1\int_\Omega\frac{\|F\|^2}{2\rho}\dx\dt
       +\frac{\eps^2}{2}\int_0^1\mathcal I(\rho(t))\dt\\
     &+\eps\bigl[\operatorname{Ent}(\nu)-\operatorname{Ent}(\mu)\bigr].
\end{aligned}
\end{equation}
Since the endpoint entropy difference is fixed, this change of variables expresses SB as a continuity-constrained transport problem with an additional Fisher-information cost, with the boundary conditions transformed accordingly \cite{chen2021stochastic}.
We retain the drift-momentum formulation because its kinetic cost is local in $(\rho,m)$ and diffusion appears only in the linear PDE constraint.

Setting $\eps=0$ recovers the dynamic OT formulation. Under appropriate hypotheses, small-noise SB minimizers converge to OT minimizers. See \cite{leonard2012schrodinger} for a precise variational convergence result.
This continuous limit motivates examining whether the discretization also recovers its OT counterpart as $\eps\to0$. 

\section{Method}
\label{sec:method}

\subsection{Optimal transport}
\label{sec:setup}

First, we begin with the optimal transport problem. We discretize the problem first and then solve the resulting convex optimization problem. Following \cite{papadakis2014optimal}, we use a collocated grid for the kinetic energy density and a staggered grid to enforce the PDE constraint. This construction also provides the starting point for the Schr\"odinger bridge problem. The grids, discrete spaces, and operators are defined in Section~\ref{sec:grids_operators}, on the time interval $[0,1]$.

\paragraph{Discrete formulation:}
Let $x=(q,b)^T\in X$ and $y=(\rho,m)^T\in Y$ be the staggered and collocated variables, respectively. The discrete mass conservation equation defines the affine set
\begin{equation}\label{eq:divFree_discrete}
 \mathcal C_h=\{x\in X:\mathcal Lx=c\},
 \qquad c=\frac1{\Delta t}(e_1\otimes\mu-e_{n_t}\otimes\nu)\in\R^{N_c}.
\end{equation}
The right-hand side is known and encodes the temporal boundary conditions. The condition $\Delta V\sum_{\ell=1}^{N_x}\mu_\ell=\Delta V\sum_{\ell=1}^{N_x}\nu_\ell$ ensures that $\mathcal C_h$ is nonempty; see Proposition~\ref{prop:ot_feasibility} in Appendix~\ref{appendix:ot_feasibility}. In particular, this holds when both endpoint densities have unit discrete mass.

Using the discrete kinetic energy \eqref{eq:prelim_discrete_action} and the interpolation relation $\mathcal Ax-y=r$, the discrete optimal transport problem reads as
\begin{equation}\label{eq:discrete_OT}
 \min_{x\in X,\;y\in Y}\ \iota_{\mathcal C_h}(x)+\mathcal J_h(y)
 \qquad\text{subject to}\qquad \mathcal Ax-y=r.
\end{equation}
Notice that this is now in the form of the convex minimization problem \eqref{eq:primal}, with $f=\iota_{\mathcal C_h}$, $g=\mathcal J_h$, and $\mathcal B=-\iden_Y$. Since $\mathcal C_h$ is a nonempty affine set in a finite-dimensional space, its indicator is proper, closed, and convex. The functional $\mathcal J_h$ has the same properties; see Proposition~\ref{prop:Jh_closed_proper_convex} in Appendix~\ref{appendix:kinetic_convexity}.

\paragraph{LADMM iteration:}
We use LADMM to simplify the update of the staggered variables. The choice of $G$ in \eqref{eq:ladmm_metric} cancels the quadratic contribution from the interpolation operator, so this update reduces to a projection onto $\mathcal C_h$. Let $\gamma>0$, $\tau>\gamma\|\mathcal A\|_2^2$, and let $z^k\in Y$ be the multiplier for the interpolation constraint. Starting from $x^0\in X$ and $y^0,z^0\in Y$, the iteration is
\begin{subequations}\label{eq:ladmm_ot}
\begin{align}
 x^{k+1}&=\proj_{\mathcal C_h}\left[x^k-\frac{\gamma}{\tau}\mathcal A^*
       \left(\mathcal Ax^k-y^k-r-\frac{z^k}{\gamma}\right)\right],\label{eq:admm_x}\\
 y^{k+1}&=\prox_{\mathcal J_h}^{1/\gamma}
       \left(\mathcal Ax^{k+1}-r-\frac{z^k}{\gamma}\right),\label{eq:admm_y}\\
 z^{k+1}&=z^k-\gamma\left(\mathcal Ax^{k+1}-y^{k+1}-r\right).\label{eq:admm_u}
\end{align}
\end{subequations}
All adjoints, proximal operators, and projections use the inner products in \eqref{eq:prelim_grid_inner_products}. On the uniform grid, the adjoint $\mathcal A^*$ is represented by $\mathcal A^T$, and $\tau>\gamma$ is sufficient for the step-size condition. Next, we give the proximal operator for $\mathcal J_h$ and the projection onto $\mathcal C_h$.

\paragraph{Proximal operator for the kinetic energy:}
The kinetic energy is a sum over collocated cells. Since the same quadrature weight appears in the cost and the squared norm, the proximal minimization separates into one problem per cell, with the weights canceled. Thus, for $\ell=1,\ldots,N_c$,
\begin{equation}\label{eq:ot_cell_prox}
 \left(\prox_{\mathcal J_h}^{1/\gamma}(\rho,m)\right)_\ell
 =\prox_{\mathcal J}^{1/\gamma}(\rho_\ell,m_\ell).
\end{equation}
The local proximal operator uses the Euclidean norm on $\R\times\R^d$ and is given by the following formula.

\begin{proposition}[{\cite[Proposition~1]{papadakis2014optimal}}]
\label{prop:prox_jh}
For $(a,p)\in\R\times\R^d$ and $\gamma>0$, one has
\begin{equation}\label{eq:ot_local_prox}
 \prox_{\mathcal J}^{1/\gamma}(a,p)=
 \begin{cases}
 \displaystyle\left(a^*,\frac{\gamma a^*}{\gamma a^*+1}p\right),&a^*>0,\\[4pt]
 (0,0),&a^*\leq0,
 \end{cases}
\end{equation}
where $a^*$ is the largest real root $\zeta$ of the cubic equation
\begin{equation}\label{eq:ot_prox_cubic}
 (\zeta-a)\left(\zeta+\frac1\gamma\right)^2
                  -\frac1{2\gamma}\|p\|_2^2=0.
\end{equation}
\end{proposition}
\begin{proof}
See \cite[Proposition~1]{papadakis2014optimal}, with proximal step size $1/\gamma$ and the density component written first.
\end{proof}
The proximal update can therefore be computed independently at each cell, in any spatial dimension. Notice that this proximal operator enforces the positivity of the density.

\paragraph{Projection onto the continuity constraint:}
The projection onto an affine set is given by
\begin{equation}\label{eq:proj_ch}
 \proj_{\mathcal C_h}(x)
 =x-\mathcal L^*(\mathcal L\mathcal L^*)^\dagger(\mathcal Lx-c).
\end{equation}
On the uniform grid, $\mathcal L^*$ is represented by $\mathcal L^T$, and the projection agrees with the Euclidean projection. Using the block form of $\mathcal L$ in \eqref{eq:prelim_spacetime_operators}, we obtain
\begin{equation}\label{eq:ot_normal_operator}
 \mathcal L\mathcal L^*
 =K_t\otimes I_{N_x}+I_{n_t}\otimes K_x.
\end{equation}
This is the negative discrete space--time Laplacian. Its temporal and spatial factors are diagonalized by the DCTs defined in Section~\ref{sec:grids_operators}. Therefore,
\begin{equation}\label{eq:pseudo-inverse}
 (\mathcal L\mathcal L^*)^\dagger
 =(T_t^T\otimes T_x^T)
 (\Lambda_t\otimes I_{N_x}+I_{n_t}\otimes\Lambda_x)^\dagger
 (T_t\otimes T_x).
\end{equation}
The appearance of the pseudoinverse could make the projection step expensive, but \eqref{eq:pseudo-inverse} reduces its evaluation to DCTs and diagonal scaling. Let $\lambda_{t,j}$ be the $j$th diagonal entry of $\Lambda_t$, and recall that $\lambda_\ell$ is the $\ell$th spatial eigenvalue. Each transformed entry is divided by $\lambda_{t,j}+\lambda_\ell$, except at $(j,\ell)=(1,1)$, where the eigenvalue is zero and the pseudoinverse entry is set to zero. Equal endpoint masses ensure that the residual $\mathcal Lx-c$ is orthogonal to this constant mode.

Thus, to evaluate \eqref{eq:proj_ch}, we form the residual, apply the spatial and temporal DCTs, scale the transformed entries, and apply the inverse transforms and the adjoint correction. No iterative linear solver is needed. Equations~\eqref{eq:ladmm_ot}, \eqref{eq:ot_cell_prox}, and \eqref{eq:pseudo-inverse}, together with Proposition~\ref{prop:prox_jh}, define the algorithm for the discrete OT problem. The same construction will be used for SB, with a different operator in the PDE constraint.

\subsection{Schr\"odinger bridge}
\label{sec:sb_method}

The SB problem is a regularized version of the OT problem. Notice that the objective function is the same as in OT; only the PDE constraint changes, from the continuity equation to the Fokker--Planck equation \eqref{eq:Ce_cont}. The parameter $\eps$ determines the strength of diffusion, and setting $\eps=0$ recovers OT.

The addition of the stiff Laplacian provides some complications to the implementation. The first difficulty is the time-step restriction imposed by an explicit treatment of diffusion. The second is that the normal operator in the projection is no longer diagonalized by the spatial and temporal DCTs. 

We begin by discretizing only in space, and then use an ETD scheme to integrate the diffusion exactly over each time interval. This removes the explicit diffusion time-step restriction. The grids and interpolation operator remain those of Section~\ref{sec:grids_operators}; the projection will use the spatial and temporal DCTs with an endpoint correction.

\paragraph{Spatial discretization and the ETD scheme:}
Let $q_h(t)$ and $b_{h,i}(t)$ be the spatially discrete density and momentum in direction $i$. Thus,
\begin{equation}\label{eq:semiDiscrete_vars}
 q_h(t)\in\R^{N_x},\qquad
 b_{h,i}(t)\in\R^{(n_i-1)\prod_{i'\ne i}n_{i'}},\qquad i=1,\ldots,d.
\end{equation}
Here the subscript $h$ indicates spatial discretization; time is still continuous. Using the spatial operators from Section~\ref{sec:grids_operators}, define $g_h(t)=\sum_{i=1}^d\mathcal D_i b_{h,i}(t)$. The semi-discrete equation reads as
\begin{equation}\label{eq:sb_semidiscrete}
 \frac{\mathrm d q_h}{\mathrm dt}+g_h=-\eps K_xq_h,
 \qquad q_h(0)=\mu,\quad q_h(1)=\nu.
\end{equation}
Taking the spatial DCT and using $K_x=T_x^T\Lambda_xT_x$, we obtain, for each spatial mode $\ell=1,\ldots,N_x$,
\[
 \frac{\mathrm d\hat q_{h,\ell}}{\mathrm dt}
   +\hat g_{h,\ell}+\eps\lambda_\ell\hat q_{h,\ell}=0.
\]
Now multiply by $e^{\eps\lambda_\ell t}$ and apply the chain rule. Integrating over $[t_j,t_{j+1}]$ gives
\begin{equation}\label{eq:etd_integrating_factor}
 \hat q_{h,\ell}(t_{j+1})
 =e^{-\eps\lambda_\ell\Delta t}\hat q_{h,\ell}(t_j)
  -\int_{t_j}^{t_{j+1}}e^{-\eps\lambda_\ell(t_{j+1}-s)}\hat g_{h,\ell}(s)\,\mathrm ds.
\end{equation}
We approximate the momentum as constant on each interval, with value $b_{i,j+1/2}$ at the staggered time point $t_{j+1/2}$, and write $g_{j+1/2}=\sum_{i=1}^d\mathcal D_i b_{i,j+1/2}$. The remaining exponential is integrated exactly. With $q_j$ denoting the fully discrete density at $t_j$, the scheme becomes
\begin{equation}\label{eq:etd_scalar_update}
 \hat q_{\ell,j+1}-\theta_\ell\hat q_{\ell,j}
       +\Delta t\,\phi_\ell\hat g_{\ell,j+1/2}=0,
 \qquad j=0,\ldots,n_t-1,
\end{equation}
where $q_0=\mu$, $q_{n_t}=\nu$, and
\begin{equation}\label{eq:etd_coefficients}
 \theta_\ell=e^{-\eps\lambda_\ell\Delta t},\qquad
 \phi_\ell=
 \begin{cases}
 \displaystyle\frac{1-e^{-\eps\lambda_\ell\Delta t}}{\eps\lambda_\ell\Delta t},&\eps\lambda_\ell>0,\\[5pt]
 1,&\eps\lambda_\ell=0.
 \end{cases}
\end{equation}
Notice that $(1-e^{-a})/a\to1$ as $a\to0$, so the second case is the continuous extension of the first. 

\paragraph{Discrete constraint and optimization problem:}
Now to write the scheme in matrix form, let $\Theta=\operatorname{diag}(\theta_1,\ldots,\theta_{N_x})$ and $\Phi=\operatorname{diag}(\phi_1,\ldots,\phi_{N_x})$, and set
\[
 \tilde{\Theta}=T_x^T\Theta T_x,\qquad \tilde\Phi=T_x^T\Phi T_x.
\]
Define the scaled temporal matrices
\begin{equation}\label{eq:etd_temporal_shifts}
 U_t=\frac1{\Delta t}\begin{pmatrix}I_{n_t-1}\\0\end{pmatrix},
 \qquad L_t=\frac1{\Delta t}\begin{pmatrix}0\\I_{n_t-1}\end{pmatrix}.
\end{equation}
Both have size $n_t\times(n_t-1)$, the zero blocks are rows, and $U_t-L_t=D_t$. As before, the free density vector $q$ stacks $q_1,\ldots,q_{n_t-1}$, excluding the fixed endpoints. Accounting for these boundary values gives the operator $\Le:X\to\R^{N_c}$ and right-hand side
\begin{equation}\label{eq:etd_constraint_operator}
 \begin{aligned}
 \Le x&=(U_t\otimes I_{N_x}-L_t\otimes\tilde{\Theta})q
       +\sum_{i=1}^d(I_{n_t}\otimes\tilde\Phi\mathcal D_i)b_i,\\
 c_\eps&=\frac1{\Delta t}(e_1\otimes\tilde{\Theta}\mu-e_{n_t}\otimes\nu).
 \end{aligned}
\end{equation}
Therefore, we write the discretized admissible set as
\begin{equation}\label{eq:SB_constriantDiscrete}
 \Ceh=\{x\in X:\Le x=c_\eps\}.
\end{equation}
The condition of equal endpoint masses is still enough to ensure that $\Ceh$ is nonempty. See Proposition~\ref{prop:etd_feasibility} in Appendix~\ref{appendix:ot_feasibility}. The discrete SB problem is then
\begin{equation}\label{eq:discrete_sb_etd}
 \min_{x\in X,\;y\in Y}\ \iota_{\Ceh}(x)+\mathcal J_h(y)
 \qquad\text{subject to}\qquad \mathcal Ax-y=r.
\end{equation}
We use the same LADMM iteration \eqref{eq:ladmm_ot}, replacing $\proj_{\mathcal C_h}$ by $\proj_{\Ceh}$. The kinetic-energy proximal update and the interpolation operator are unchanged.

\begin{proposition}[Mass conservation of the ETD scheme]\label{prop:etd_mass_conservation}
For $\eps\geq0$ and $\Delta t>0$, the ETD update
\begin{equation}\label{eq:etd_physical_update}
 q_{j+1}=\tilde{\Theta}q_j-\Delta t\,\tilde\Phi g_{j+1/2},
 \qquad g_{j+1/2}=\sum_{i=1}^d\mathcal D_i b_{i,j+1/2},
\end{equation}
with zero normal momentum on the spatial boundary, conserves discrete total mass:
\[
 \Delta V\,\mathbf1_{N_x}^Tq_{j+1}
 =\Delta V\,\mathbf1_{N_x}^Tq_j,
 \qquad j=0,\ldots,n_t-1.
\]
\end{proposition}
\begin{proof}
See Appendix~\ref{appendix:etd_mass_conservation}.
\end{proof}

\begin{remark}[Recovery of the OT constraint]\label{rem:etd_ot_limit}
For a fixed grid, as $\eps\to0$, we have $\theta_\ell\to1$ and $\phi_\ell\to1$ for every spatial mode. Thus $\tilde{\Theta},\tilde\Phi\to I_{N_x}$ and, since $U_t-L_t=D_t$,
\[
 \Le\longrightarrow\mathcal L,\qquad c_\eps\longrightarrow c.
\]
In particular, setting $\eps=0$ gives exactly the discrete OT constraint \eqref{eq:divFree_discrete} and optimization problem \eqref{eq:discrete_OT}. This establishes recovery of the discrete formulation.
\end{remark}

\paragraph{Projection onto the ETD constraint:}
Now we work on the projection onto $\Ceh$. As in the OT case, it is given by
\begin{equation}\label{eq:etd_projection}
 \proj_{\Ceh}(x)=x-\Le^*(\Le\Le^*)^\dagger(\Le x-c_\eps).
\end{equation}
The uniform-grid inner products again allow us to represent the adjoint by the transpose. Using \eqref{eq:etd_constraint_operator} and $K_x=\sum_{i=1}^d\mathcal D_i\mathcal D_i^T$, we obtain
\begin{equation}\label{eq:LeLeT}
 \begin{aligned}
 \Le\Le^*
 ={}&U_tU_t^T\otimes I_{N_x}+L_tL_t^T\otimes\tilde{\Theta}^2\\
    &-(U_tL_t^T+L_tU_t^T)\otimes\tilde{\Theta}
      +I_{n_t}\otimes\tilde\Phi K_x\tilde\Phi.
 \end{aligned}
\end{equation}
Notice the cross term $-(U_tL_t^T+L_tU_t^T)\otimes\tilde{\Theta}$ in \eqref{eq:LeLeT}. Although the spatial DCT diagonalizes $\tilde{\Theta}$, the temporal DCT does not generally diagonalize $U_tL_t^T+L_tU_t^T$. The factors $U_tU_t^T$ and $L_tL_t^T$ are also not individually diagonalized by the temporal DCT. In the OT case, however, these terms combine as
\[
 U_tU_t^T+L_tL_t^T-(U_tL_t^T+L_tU_t^T)
 =(U_t-L_t)(U_t-L_t)^T=K_t.
\]
For a spatial mode with $\theta_\ell\ne1$, the coefficients are instead $1$, $\theta_\ell^2$, and $-\theta_\ell$, so this cancellation no longer occurs. As shown below, the resulting temporal matrix differs from a shifted and scaled $K_t$ only at the two endpoints. This is the rank-two correction needed after the temporal DCT.

Let $f=\Le x-c_\eps$ be the residual and $w=(\Le\Le^*)^\dagger f$. Taking the spatial DCT separates the normal equation into temporal systems
\begin{equation}\label{eq:etd_mode_matrix}
 M_\ell\hat w_\ell=\hat f_\ell,\qquad
 M_\ell=(U_t-\theta_\ell L_t)(U_t-\theta_\ell L_t)^T
             +\phi_\ell^2\lambda_\ell I_{n_t},
 \quad \ell=1,\ldots,N_x.
\end{equation}
Here $\hat f=(I_{n_t}\otimes T_x)f$ and $\hat f_\ell,\hat w_\ell\in\R^{n_t}$ collect the temporal values at spatial mode $\ell$, as in Section~\ref{sec:grids_operators}. Each $M_\ell$ is tridiagonal. On a uniform temporal grid, we solve these systems using a temporal DCT and a correction at the two endpoints. On a non-uniform temporal grid the temporal DCT is no longer available, and the corresponding systems are solved by a tridiagonal method. See Section~\ref{sec:non-uniform grid}.

\subsubsection{Temporal DCT with a rank-two correction}
First, recall the Sherman--Morrison--Woodbury formula. Let $Q\in\R^{n\times n}$, $U,V\in\R^{n\times2}$, and $R\in\R^{2\times2}$. If $Q$ and $Q+URV^T$ are invertible, then
\begin{equation}\label{eq:woodbury_rank_two_general}
 (Q+URV^T)^{-1}
 =Q^{-1}-Q^{-1}UR(I_2+V^TQ^{-1}UR)^{-1}V^TQ^{-1}.
\end{equation}
The correction $URV^T$ has rank at most two. Thus, once we can apply $Q^{-1}$, the additional inverse in \eqref{eq:woodbury_rank_two_general} is only $2\times2$ \cite{higham2002accuracy}. Notice that this form does not require $R$ to be invertible, so it also includes the case $R=0$.

We now write our temporal matrix $M_\ell$ in this form. The idea is to choose $Q_\ell$ so that it is diagonalized by the temporal DCT. A natural starting point is the temporal operator $K_t$ from the OT projection, which has this property. We therefore choose $Q_\ell$ to be a shifted and scaled version of $K_t$. For $n_t\geq2$, let $V=(e_1,e_{n_t})\in\R^{n_t\times2}$. With the following choices, we have
\begin{equation}\label{eq:etd_rank_two}
 \begin{aligned}
 \sigma_\ell&=\frac{(1-\theta_\ell)^2}{\Delta t^2}+\phi_\ell^2\lambda_\ell,
 &Q_\ell&=\theta_\ell K_t+\sigma_\ell I_{n_t},\\
 R_\ell&=\frac{1-\theta_\ell}{\Delta t^2}
       \begin{pmatrix}\theta_\ell&0\\0&-1\end{pmatrix},
 &M_\ell&=Q_\ell+VR_\ell V^T.
 \end{aligned}
\end{equation}
Thus, the general formula applies with $Q=Q_\ell$, $U=V=(e_1,e_{n_t})$, and $R=R_\ell$.

Since $K_t=T_t^T\Lambda_tT_t$, the matrix $Q_\ell$ is diagonalized by the temporal DCT. For every non-constant spatial mode $\ell>1$,
\begin{equation}\label{eq:etd_temporal_inverse}
 Q_\ell^{-1}=T_t^T\operatorname{diag}_{j=1}^{n_t}
       \left(\frac1{\theta_\ell\lambda_{t,j}+\sigma_\ell}\right)T_t,
\end{equation}
where $\lambda_{t,j}$ are the temporal eigenvalues defined in Section~\ref{sec:setup}. Both $Q_\ell$ and $M_\ell$ are positive definite because $\phi_\ell^2\lambda_\ell>0$, so the invertibility assumptions in \eqref{eq:woodbury_rank_two_general} hold. To apply the formula repeatedly, precompute
\[
 Z_\ell=Q_\ell^{-1}V,\qquad
 S_\ell=R_\ell(I_2+V^TZ_\ell R_\ell)^{-1}.
\]
Applying \eqref{eq:woodbury_rank_two_general} to $\hat f_\ell$ now gives
\begin{equation}\label{eq:etd_woodbury_solve}
 v_\ell=Q_\ell^{-1}\hat f_\ell,\qquad
 \hat w_\ell=v_\ell-Z_\ell S_\ell V^Tv_\ell.
\end{equation}
Here $Z_\ell$ contains the two endpoint correction vectors, and $S_\ell$ is the $2\times2$ matrix that combines them. When $\eps=0$, $R_\ell=0$, so $S_\ell=0$ and the correction vanishes.

For the constant spatial mode, $\theta_1=\phi_1=1$ and $\lambda_1=0$, so $M_1=Q_1=K_t$. We use
\begin{equation}\label{eq:etd_constant_mode}
 \hat w_1=T_t^T\Lambda_t^\dagger T_t\hat f_1,
\end{equation}
setting the constant temporal coefficient to zero. Equal endpoint masses ensure compatibility with this singular system.

For repeated projections, the matrices $Z_\ell,S_\ell$ and the inverse eigenvalues in \eqref{eq:etd_temporal_inverse} are computed once for a fixed grid and diffusion coefficient. Each subsequent solve uses a temporal DCT, diagonal scaling, an inverse temporal DCT, and two correction vectors per spatial mode. The spatial eigenvalues $\lambda_\ell$ already include all $d$ directions, so the same construction applies in any dimension. For fixed $d$, the transforms require $\mathcal O(N_c\log N_c)$ operations, the corrections require $\mathcal O(N_c)$ operations, and storage is $\mathcal O(N_c)$.

Algorithm~\ref{alg:proj_Ceh_etd} summarizes the projection. Let $a_\ell\in\R^{n_t}$ have entries $(a_\ell)_j=(\theta_\ell\lambda_{t,j}+\sigma_\ell)^{-1}$ for $\ell>1$, and let $\odot$ denote componentwise multiplication. The matrices $\tilde{\Theta}$ and $\tilde\Phi$ are applied through their spatial DCT representations, without forming dense matrices.

All spatial modes are processed together using batched temporal DCTs; diagonal scaling and rank-two corrections use elementwise array operations with broadcasting, without a sequential sweep through time.

\begin{algorithm}[tbp]
\caption{Uniform-grid ETD projection using spatial and temporal DCTs}
\label{alg:proj_Ceh_etd}
\begin{algorithmic}[1]
\REQUIRE $x=(q,b)^T\in X$; precomputed $c_\eps,\Theta,\Phi$ and $a_\ell,Z_\ell,S_\ell$ for $\ell=2,\ldots,N_x$.
\ENSURE $x_{\mathrm{out}}=\proj_{\Ceh}(x)$.
\STATE $f\gets\Le x-c_\eps$,\quad $\hat f\gets(I_{n_t}\otimes T_x)f$.
\STATE $\hat w_1\gets T_t^T\Lambda_t^\dagger T_t\hat f_1$.
\STATE \textbf{Batched over all spatial modes $\ell=2,\ldots,N_x$:}
\STATE \quad $v_\ell\gets T_t^T\bigl(a_\ell\odot(T_t\hat f_\ell)\bigr)$.
\STATE \quad $\hat w_\ell\gets v_\ell-Z_\ell S_\ell(V^Tv_\ell)$.
\STATE $w\gets(I_{n_t}\otimes T_x^T)\hat w$.
\STATE $q_{\mathrm{out}}\gets q-(U_t^T\otimes I_{N_x}-L_t^T\otimes\tilde{\Theta})w$.
\STATE $(b_i)_{\mathrm{out}}\gets b_i-(I_{n_t}\otimes\mathcal D_i^T\tilde\Phi)w,\quad i=1,\ldots,d$.
\RETURN $x_{\mathrm{out}}=(q_{\mathrm{out}},(b_1)_{\mathrm{out}},\ldots,(b_d)_{\mathrm{out}})^T$.
\end{algorithmic}
\end{algorithm}

\section{Extensions}\label{sec:extensions}

\subsection{Non-uniform temporal grid}\label{sec:non-uniform grid}

A non-uniform temporal grid allows us to place more time points near the endpoints, where the density may change rapidly for larger $\eps$. The spatial grid, the kinetic energy, and the LADMM iteration \eqref{eq:ladmm_ot} are unchanged. What changes is the quadrature in time, and with it the adjoints and the projection onto the ETD constraint. The spatial DCT still separates the modes, but the ETD coefficients now depend on the time interval, so the temporal DCT with a rank-two correction no longer applies. Instead, each spatial mode leads to a tridiagonal system in time. We present the construction for $d=1$. In higher dimensions only the spatial transform $T_x$ and the eigenvalues $\lambda_\ell$ change.

\paragraph{Temporal grid:}
The construction below applies to any temporal grid $0=t_0<t_1<\cdots<t_{n_t}=1$. We set
\begin{equation}\label{eq:nu_steps}
 \Delta t_j=t_j-t_{j-1}\quad(1\leq j\leq n_t),
 \qquad
 \overline{\Delta t}_j=\frac{\Delta t_j+\Delta t_{j+1}}2\quad(1\leq j<n_t).
\end{equation}
In this paper, we use the Chebyshev--Gauss--Lobatto nodes mapped to $[0,1]$,
\begin{equation}\label{eq:1d-chebyshev}
 t_j=\frac{1-\cos(\pi j/n_t)}{2},\qquad j=0,\ldots,n_t.
\end{equation}
These nodes are symmetric about $t=1/2$ and cluster at both endpoints. The first and last intervals have length $\sin^2(\pi/(2n_t))\approx\pi^2/(4n_t^2)$, while the intervals near $t=1/2$ have length approximately $\pi/(2n_t)$. Thus the endpoint layers are resolved at a scale of $n_t^{-2}$ with $n_t$ intervals, at the price of a grid that is coarser than the uniform one by a factor of $\pi/2$ in the middle of the time interval.

Within each space--time cell $[x_i,x_{i+1}]\times[t_{j-1},t_j]$, the variables keep the positions shown in Figure~\ref{fig:staggered_grid_prelim}. The collocated variables lie at the center of the cell, the staggered density at the centers of its bottom and top edges, and the staggered momentum at the centers of its left and right edges. What changes is the size of the cells. The cells in the $j$th time interval now have height $\Delta t_j$, so in Figure~\ref{fig:staggered_grid_prelim} the rows of cells would have varying heights. Accordingly, the staggered density $q_j\in\R^{n_x}$ lies at the interior node $t_j$, for $1\leq j<n_t$. The staggered momentum $b_{j-1/2}\in\R^{n_x-1}$ and the collocated variables $\rho_{j-1/2},m_{j-1/2}\in\R^{n_x}$ lie at the midpoint $t_{j-1/2}=(t_{j-1}+t_j)/2$ of the $j$th interval, for $1\leq j\leq n_t$. Note that an interior node $t_j$ is in general no longer halfway between the neighboring midpoints $t_{j-1/2}$ and $t_{j+1/2}$.

\paragraph{Inner products:}
A field at $t_{j-1/2}$ is weighted by the interval length $\Delta t_j$, while the density at the node $t_j$ is weighted by $\overline{\Delta t}_j$, the distance between the two neighboring midpoints. Thus
\begin{equation}\label{eq:nu_inner_products}
 \begin{aligned}
 \langle x,x'\rangle_X
 &=\Delta x\Biggl(\sum_{j=1}^{n_t-1}\overline{\Delta t}_j\,q_j^Tq_j'
   +\sum_{j=1}^{n_t}\Delta t_j\,b_{j-1/2}^Tb_{j-1/2}'\Biggr),\\
 \langle y,y'\rangle_Y
 &=\Delta x\sum_{j=1}^{n_t}\Delta t_j\left(\rho_{j-1/2}^T\rho_{j-1/2}'
   +m_{j-1/2}^Tm_{j-1/2}'\right).
 \end{aligned}
\end{equation}
In the notation of \eqref{eq:weighted_inner_products}, let $H_t=\operatorname{diag}(\Delta t_1,\ldots,\Delta t_{n_t})$ and $\overline H_t=\operatorname{diag}(\overline{\Delta t}_1,\ldots,\overline{\Delta t}_{n_t-1})$. Then
\begin{equation}\label{eq:nu_weights}
 W_X=\Delta x\operatorname{diag}\bigl(\overline H_t\otimes I_{n_x},\,H_t\otimes I_{n_x-1}\bigr),
 \qquad
 W_Y=\Delta x\operatorname{diag}\bigl(H_t\otimes I_{n_x},\,H_t\otimes I_{n_x}\bigr).
\end{equation}
The kinetic energy \eqref{eq:prelim_discrete_action} uses the cell weights $\Delta x\,\Delta t_j$. These are the weights of $Y$, so they still cancel in the proximal minimization, and the cellwise formula of Proposition~\ref{prop:prox_jh} is unchanged.

\paragraph{Interpolation and its adjoint:}
Since $t_{j-1/2}$ is the midpoint of its interval, the interpolation $\mathcal A$ and the offset $r$ are the same as on the uniform grid: the density block of $\mathcal Ax-r$ is $\tfrac12(q_{j-1}+q_j)$ for $1\leq j\leq n_t$, with $q_0=\mu$ and $q_{n_t}=\nu$. The adjoint is no longer the transpose. From $\mathcal A^*=W_X^{-1}\mathcal A^TW_Y$, the momentum block is still $I_{n_t}\otimes A_x^T$, and the density block becomes the weighted average
\begin{equation}\label{eq:nu_interp_adjoint}
 (\mathcal A^*y)_{j}
 =\frac{\Delta t_j\,\rho_{j-1/2}+\Delta t_{j+1}\,\rho_{j+1/2}}
       {\Delta t_j+\Delta t_{j+1}},
 \qquad 1\leq j<n_t.
\end{equation}
The step-size condition is also unchanged. By convexity of the square,
\[
 \sum_{j=1}^{n_t}\Delta t_j\Bigl\|\frac{q_{j-1}+q_j}2\Bigr\|_2^2
 \leq\sum_{j=1}^{n_t}\Delta t_j\,\frac{\|q_{j-1}\|_2^2+\|q_j\|_2^2}2
 =\sum_{j=1}^{n_t-1}\overline{\Delta t}_j\|q_j\|_2^2
\]
for $q_0=q_{n_t}=0$. Together with $\|A_x\|_2\leq1$, this gives $\|\mathcal Ax\|_Y\leq\|x\|_X$, so $\tau>\gamma$ remains sufficient for any temporal grid. This is the reason for the weight $\overline{\Delta t}_j$ in \eqref{eq:nu_inner_products}.

\paragraph{ETD constraint:}
We repeat the derivation of Section~\ref{sec:sb_method} on the interval $[t_{j-1},t_j]$. Integrating \eqref{eq:sb_semidiscrete} with the momentum held constant at $b_{j-1/2}$ gives, for each spatial mode $\ell=1,\ldots,n_x$,
\begin{equation}\label{eq:nu_etd_update}
 \hat q_{\ell,j}-\theta_{\ell,j}\hat q_{\ell,j-1}
   +\Delta t_j\,\phi_{\ell,j}\,\hat g_{\ell,j-1/2}=0,
 \qquad j=1,\ldots,n_t,
\end{equation}
where $g_{j-1/2}=D_xb_{j-1/2}$, $q_0=\mu$, $q_{n_t}=\nu$, and the coefficients \eqref{eq:etd_coefficients} are evaluated with the local step:
\begin{equation}\label{eq:nu_etd_coefficients}
 \theta_{\ell,j}=e^{-\eps\lambda_\ell\Delta t_j},\qquad
 \phi_{\ell,j}=
 \begin{cases}
 \displaystyle\frac{1-e^{-\eps\lambda_\ell\Delta t_j}}{\eps\lambda_\ell\Delta t_j},&\eps\lambda_\ell>0,\\[5pt]
 1,&\eps\lambda_\ell=0.
 \end{cases}
\end{equation}
The diffusion is therefore still integrated exactly on every interval, however small. Dividing \eqref{eq:nu_etd_update} by $\Delta t_j$ and collecting the temporal values of each mode, $\hat q_\ell\in\R^{n_t-1}$ and $\hat g_\ell\in\R^{n_t}$, we obtain
\begin{equation}\label{eq:nu_mode_constraint}
 D_{t,\ell}\,\hat q_\ell+\Phi_{t,\ell}\,\hat g_\ell=\hat c_\ell,
 \qquad
 \hat c_\ell=\frac{\theta_{\ell,1}\hat\mu_\ell}{\Delta t_1}e_1
            -\frac{\hat\nu_\ell}{\Delta t_{n_t}}e_{n_t},
\end{equation}
with $\Phi_{t,\ell}=\operatorname{diag}(\phi_{\ell,1},\ldots,\phi_{\ell,n_t})$ and the $n_t\times(n_t-1)$ bidiagonal matrix
\begin{equation}\label{eq:nu_time_difference}
 D_{t,\ell}=
 \begin{pmatrix}
  \frac1{\Delta t_1} & & \\[2pt]
  -\frac{\theta_{\ell,2}}{\Delta t_2} & \frac1{\Delta t_2} & \\
   & \ddots & \ddots \\
   & -\frac{\theta_{\ell,n_t-1}}{\Delta t_{n_t-1}} & \frac1{\Delta t_{n_t-1}} \\[2pt]
   & & -\frac{\theta_{\ell,n_t}}{\Delta t_{n_t}}
 \end{pmatrix}.
\end{equation}
Equations \eqref{eq:nu_mode_constraint} for $\ell=1,\ldots,n_x$ define the operator $\Le$ and right-hand side $c_\eps$ on the non-uniform grid, and we keep the notation $\Ceh=\{x\in X:\Le x=c_\eps\}$ and the optimization problem \eqref{eq:discrete_sb_etd}. On a uniform grid, $D_{t,\ell}=U_t-\theta_\ell L_t$ and we recover \eqref{eq:etd_constraint_operator}. When $\eps\lambda_\ell=0$, $D_{t,\ell}$ reduces to the non-uniform difference matrix $D_t=H_t^{-1}D(n_t,1)$, so setting $\eps=0$ gives the OT constraint on the same grid, as in Remark~\ref{rem:etd_ot_limit}. Proposition~\ref{prop:etd_mass_conservation} holds on each interval with $\Delta t$ replaced by $\Delta t_j$, and equal endpoint masses again ensure that $\Ceh$ is nonempty. See Appendix~\ref{appendix:etd_tridiagonal}.

\paragraph{Projection onto the constraint:}
The projection formula \eqref{eq:etd_projection} still holds, but the adjoint of $\Le$ is no longer its transpose:
\[
 \proj_{\Ceh}(x)=x-\Le^*(\Le\Le^*)^\dagger(\Le x-c_\eps).
\]
Writing the adjoint in terms of the transpose as in Section~\ref{sec:notation_convex}, with $f=\Le x-c_\eps$, this becomes
\begin{equation}\label{eq:nu_projection}
 \proj_{\Ceh}(x)=x-W_X^{-1}\Le^Tw,
 \qquad
 \Le W_X^{-1}\Le^T\,w=f.
\end{equation}
Thus the projection involves only transposes and $W_X$. Any solution $w$ of the normal equation in \eqref{eq:nu_projection} gives the same projection, since two solutions differ by an element of the kernel of $\Le^T$. The constant factor $\Delta x$ of $W_X$ only rescales $w$, so from here on we omit it and use $W_X=\operatorname{diag}(\overline H_t\otimes I_{n_x},H_t\otimes I_{n_x-1})$. Because the weights \eqref{eq:nu_weights} act only in time, the spatial DCT separates the normal equation exactly as before, and the temporal systems are
\begin{equation}\label{eq:nu_mode_matrix}
 M_\ell\hat w_\ell=\hat f_\ell,\qquad
 M_\ell=D_{t,\ell}\overline H_t^{-1}D_{t,\ell}^T
        +\lambda_\ell\,H_t^{-1}\Phi_{t,\ell}^2,
 \qquad \ell=1,\ldots,n_x.
\end{equation}
The first term comes from the density block and the second from the momentum block, using $D_xD_x^T=T_x^T\Lambda_xT_x$. On a uniform grid, $M_\ell$ equals the matrix in \eqref{eq:etd_mode_matrix} divided by $\Delta t$. Each $M_\ell$ is symmetric and tridiagonal. For every non-constant mode $\ell>1$ it is positive definite, so it is solved by the Thomas algorithm in $\mathcal O(n_t)$ operations. The entries of $M_\ell$ and the proof are given in Lemma~\ref{lem:nu_tridiagonal} of Appendix~\ref{appendix:etd_tridiagonal}. For the constant mode, $M_1=D_t\overline H_t^{-1}D_t^T$ is singular, and equal endpoint masses make the system compatible. Once $\hat w$ is known, the correction in \eqref{eq:nu_projection} reads, mode by mode,
\begin{equation}\label{eq:nu_correction}
 \hat q_\ell\gets\hat q_\ell-\overline H_t^{-1}D_{t,\ell}^T\hat w_\ell,
 \qquad
 b_{j-1/2}\gets b_{j-1/2}-\frac1{\Delta t_j}D_x^T\tilde\Phi_jw_j,
\end{equation}
where $w_j=T_x^T\hat w_{\cdot,j}\in\R^{n_x}$ and $\tilde\Phi_j=T_x^T\operatorname{diag}(\phi_{1,j},\ldots,\phi_{n_x,j})T_x$. The complete procedure is given in Algorithm~\ref{alg:proj_Ceh_nu}. Compared with Algorithm~\ref{alg:proj_Ceh_etd}, the temporal DCTs and rank-two corrections are replaced by one tridiagonal solve per spatial mode. The total work is $\mathcal O(N_c\log N_c)$ for the spatial transforms and $\mathcal O(N_c)$ for the tridiagonal solves. The solves are batched over the spatial modes, but the elimination is sequential in time.

\subsection{Unbalanced Schr\"{o}dinger bridge}\label{sec:unbalanced_formulation}

There are cases where one does not wish for the mass to stay constant and instead wants to allow for mass creation or destruction. Therefore, the unbalanced optimal transport problem was created, in which the Benamou--Brenier formulation is modified by adding a source term to the continuity equation and penalizing it in the cost; the resulting distance is known as the Wasserstein--Fisher--Rao (or Hellinger--Kantorovich) metric \cite{kondratyev2016new,chizat2018interpolating,liero2018optimal}. We use the dynamic formulation of its diffusive counterpart, the regularized unbalanced problem \cite{lee2021generalized,baradat2025regularized,chen2024unbalanced}. For this problem, after a change of variables, the problem reads as
\begin{align}
    \min_{(\rho,(m,s))\in \Ces} \int_0^1\int_{\Omega} \J(\rho,(m,s)) \dx \dt.
\end{align}

This adds the Fisher--Rao term of \cite{chizat2018interpolating} to the kinetic energy. The scaled source $s$ enters the PDE constraint through the additive source density $s/\delta$, allowing mass creation ($s>0$) and mass destruction ($s<0$). Another strength of this discretization chosen for the SB problem is that the LADMM solver retains a similar structure in the unbalanced form. The same formulation still applies: the projection onto the constraint set is still computed with a spatial DCT followed by a temporal DCT with a rank-two correction, as in Section~\ref{sec:sb_method}, and the other step remains a proximal map of the kinetic energy.

\begin{align} \label{eq:FP_set}
    \Ces = \left\{(\rho,(m,s)) \;:\; \partial_t \rho + \nabla \cdot m = \eps \Delta \rho + \frac{1}{\delta}s, \quad
    \rho(0,\cdot)=\mu, \quad \rho(1,\cdot)=\nu \right\}.
\end{align}

\section{Numerical experiments}
\label{sec:experiments}

In this section, we will present numerical results and validations for problems in one to three dimensions. The one-dimensional results will largely validate the code through grid convergence studies and show when non-uniform grids are needed to accommodate quick changes near the initial and terminal times. The two-dimensional results will validate that the code extends to multiple dimensions and can also capture effects (anisotropic Gaussian) not seen in one dimension. Lastly, the three-dimensional results will show that the implementation can be applied to real problems and have a reasonable runtime. The continuum Neumann reference used for the Gaussian comparisons is computed by Sinkhorn iteration \cite{cuturi2013sinkhorn,chen2016entropic} with the Neumann heat kernel on $[0,1]$ \cite[Chapter~1]{davies1989heat}.

\subsection{1D results}
\label{sec:results_1d}

We consider $x,t\in[0,1]$. All LADMM results in this subsection use the ETD projection, $\tau=1.01\gamma$ with $\gamma$ fixed within each run, at most 20,000 iterations, and double-precision arithmetic on a MacBook Air M1 with 8 cores and 16 GB of memory.

Errors are measured in the staggered variables $x=(q,b)^T$ of Section~\ref{sec:grids_operators}. Let $x^{\mathrm{ref}}=(q^{\mathrm{ref}},b^{\mathrm{ref}})^T$ denote the reference density and momentum sampled at the same staggered nodes. All balanced convergence tables report the relative joint error
\begin{equation}\label{eq:1d-state-error}
 E_{q,b}=\frac{\|x-x^{\mathrm{ref}}\|_X}{\|x^{\mathrm{ref}}\|_X},
\end{equation}
where $\|\cdot\|_X$ is induced by \eqref{eq:prelim_grid_inner_products} on uniform grids and by \eqref{eq:nu_inner_products} on non-uniform grids. For the unbalanced problem of Section~\ref{sec:unbalanced_formulation}, the source $s$ is added to both norms with the cell weights $\Delta x\,\Delta t$, and the error is denoted by $E_{q,(b,s)}$. When $n_t=n_x=n$, we write $E_n=E_{q,b}$ and also report the maximum density error $M_n=\|q-q^{\mathrm{ref}}\|_\infty$. All reported errors contain both the discretization error and the optimization error remaining after finitely many iterations.

\subsubsection{Effect of diffusion and accuracy near optimal transport}
\label{sec:1d-small-epsilon}

\begin{figure}[htbp]
  \centering
  \includegraphics[width=0.8\textwidth]{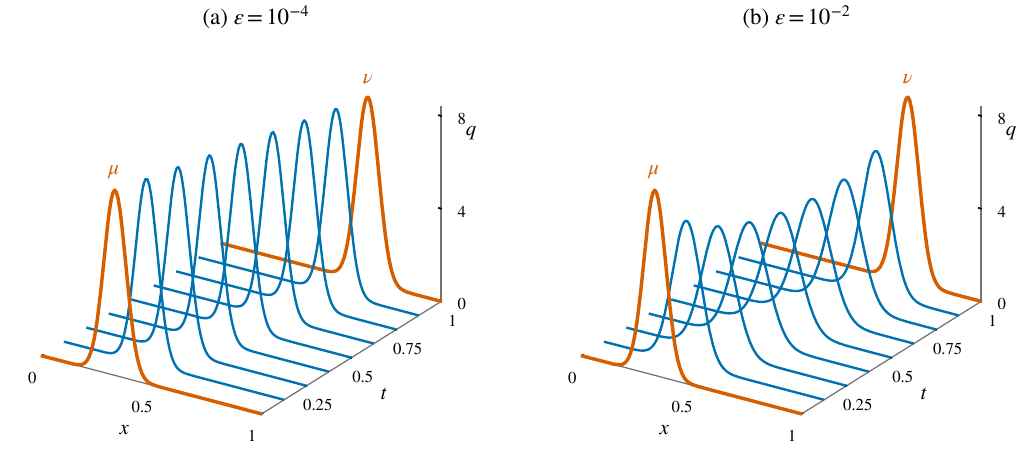}
  \caption{Gaussian density evolution: (a) $\eps=10^{-4}$ and (b) $\eps=10^{-2}$.  LADMM was run on grids of size $n_t=n_x=128$ for 20,000 iterations for each case. The penalty parameter $\gamma$ was 0.3 for $\eps = 10^{-4}$ and $\gamma=10$ for $\eps=10^{-2}$ while $\tau = 1.01\gamma$. Curves show the saved staggered density $q$ at different times while orange highlights the prescribed $\mu$ and $\nu$.}
  \label{fig:1d-gaussian-evolution}
\end{figure}

The dynamics between two Gaussians for both the OT and Schr\"odinger bridge problems, on the real line, have closed-form solutions. Thus, we begin with the example where $\mu = \mathcal{N}(1/3,0.05^2)$ and $\nu=\mathcal{N}(2/3,0.05^2)$ are Gaussians with means 1/3 and 2/3 and the same standard deviation $\sigma = 0.05$; the second argument of $\mathcal N$ denotes the variance. The endpoint cell averages are approximated by sampling at the spatial cell centers, then normalized to unit mass using the discrete spatial quadrature. Figure~\ref{fig:1d-gaussian-evolution} compares $\eps=10^{-4}$ and $10^{-2}$ to show the known influence $\eps$ has on the trajectories. The $\eps=10^{-4}$ case produces a result that looks like a pure translation similar to the OT solution, whereas $\eps=10^{-2}$ produces diffusion until $t=\frac12$, after which reverse diffusion takes over.

Since the discretizations of the integrals and PDE constraints are second-order accurate, if the optimization error for LADMM is low enough, second-order accuracy should be visible as we refine the grid. The SB problem is defined on the real line with no spatial boundary conditions; however, while $\eps$ is small enough, the mass near the spatial boundaries will be negligible at all times. Therefore, the analytic solution \[\rho_t = \mathcal{N}\left(\frac{(1+t)}{3} , \sigma^2+2 \left[\sqrt{\sigma^4+\eps^2} - \sigma^2\right] t(1-t) \right)  \quad \mathrm{and} \quad v_t  = \frac13 + \frac{\left(\sqrt{\sigma^4+\eps^2}\right)(1-2t) - \eps}{\left[\sqrt{\sigma^4+\eps^2} - \sigma^2\right] t(1-t) }\left(x -  \frac{1+t}{3}\right), \] will be used as the reference for the grid refinement in Table~\ref{tab:1d-small-epsilon}, where $v_t = \frac {m_t} {\rho_t}$ is the velocity. Here, it is shown that we retain second-order convergence as $\eps$ tends to zero. Therefore, we see that not only can this algorithm run stably for low $\eps$-values, but the SB solutions also approach the OT solutions as $\eps \to 0$ as in the results in \cite{leonard2012schrodinger, mikami2004monge, leonard2013survey}.

\begin{table}[htbp]
\centering
\small
\caption{Gaussian density and momentum error near the OT limit. Results from the LADMM simulations with penalty parameter $\gamma$  after 20,000 iterations are compared with the real-line analytical Gaussian SB solution, with its OT limit at $\eps=0$. $E_n=E_{q,b}$ uses the native staggered nodes and the weights in \eqref{eq:1d-state-error}. $p=\log_2(E_{128}/E_{256})$.}
\label{tab:1d-small-epsilon}
\setlength{\tabcolsep}{4pt}
\begin{tabular}{lrrrrrr}
\toprule
$\eps$ & $E_{32}$ & $E_{64}$ & $E_{128}$ & $E_{256}$ & $p$ & $\gamma$\\
\midrule
$0$ & $7.53\!\times\!10^{-3}$ & $1.22\!\times\!10^{-3}$ & $2.55\!\times\!10^{-4}$ & $6.71\!\times\!10^{-5}$ & 1.93 & 0.3\\
$10^{-8}$ & $7.53\!\times\!10^{-3}$ & $1.22\!\times\!10^{-3}$ & $2.55\!\times\!10^{-4}$ & $6.71\!\times\!10^{-5}$ & 1.93 & 0.3\\
$10^{-4}$ & $8.06\!\times\!10^{-3}$ & $1.45\!\times\!10^{-3}$ & $3.17\!\times\!10^{-4}$ & $8.47\!\times\!10^{-5}$ & 1.90 & 0.3\\
$10^{-3}$ & $2.71\!\times\!10^{-2}$ & $6.80\!\times\!10^{-3}$ & $1.63\!\times\!10^{-3}$ & $4.03\!\times\!10^{-4}$ & 2.02 & 1\\
\bottomrule
\end{tabular}
\end{table}

\subsubsection{Temporal boundary layers and non-uniform grids}
\label{sec:1d-temporal-resolution}

\begin{figure}[htbp]
  \centering
  \includegraphics[width=0.7\textwidth]{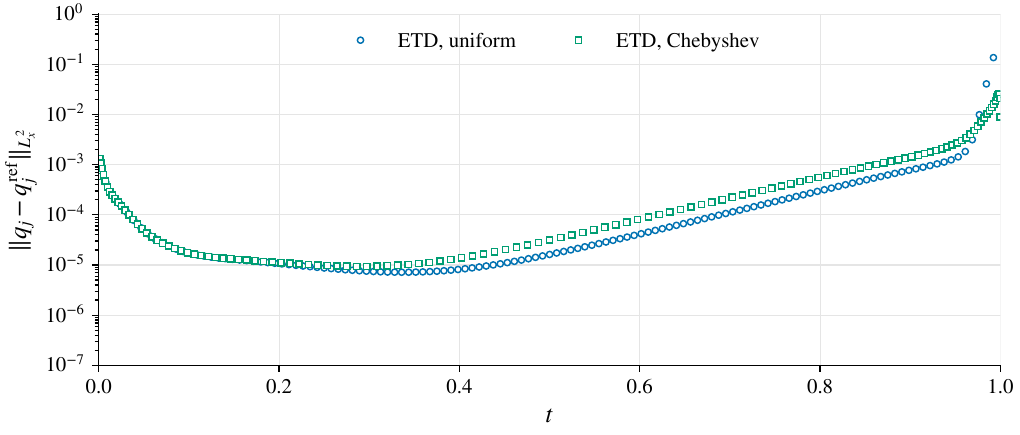}
  \caption{Gaussian density error at $\eps=1$ in space as a function of time. 20,000 iterations of LADMM with $\gamma=1000$ were used to obtain the curves for both the uniform and non-uniform grids. The reference is computed by Sinkhorn. On the y-axis, the subscript $j$ stands for the temporal index.}
  \label{fig:1d-boundary-error}
\end{figure}

As $\eps$ continues to grow and diffusion becomes stronger, the time scales near $t=0,1$ become faster and it becomes more difficult to capture with uniform grids. Therefore, the non-uniform grids from Section~\ref{sec:non-uniform grid} are used to improve the accuracy. In Figure~\ref{fig:1d-boundary-error},  the non-uniform grid containing the Chebyshev nodes in time produces a higher error at intermediate times than the uniform grid since it is coarser there. However, near the $t=1$ boundary it is clear the non-uniform grid improves the error over the uniform grid. For this reason, second-order convergence could not be recovered for the uniform grid at higher values of $\eps$ as seen in Table~\ref{tab:1d-gaussian-grading}.

\FloatBarrier

Since Sinkhorn could also have errors at the boundary, in order to isolate what was causing this, the initial and terminal densities were changed so that the SB problem has a closed-form solution to compare against. We construct this benchmark by prescribing the positive Schr\"odinger potentials of Section~\ref{sec:ot_sb_preliminaries}, $\chi_0(x)=[1+a\cos(\pi x)]/\sqrt Z$ and $\psi_1(x)=[1-a\cos(\pi x)]/\sqrt Z$, with $a=0.8$ and the normalization constant $Z=1-\tfrac12a^2e^{-\eps\pi^2}$. These are auxiliary functions that determine the endpoint densities $\mu$ and $\nu$. Let $\mathcal H_t=e^{\eps t\Delta_N}$ denote evolution by the heat equation for time $t$ with homogeneous Neumann boundary conditions \cite[Chapter~1]{davies1989heat}. The forward and backward potentials are $\chi_t=\mathcal H_t \chi_0$ and $\psi_t=\mathcal H_{1-t}\psi_1$ as in \eqref{eq:sb_heat_potentials}. Their product gives the exact bridge \cite[Theorems~3.2--3.3]{leonard2013survey}:
\begin{equation}\label{eq:1d-cosine-reference}
 \rho^{\mathrm{ex}}(t,x)=\chi_t(x)\psi_t(x)=
 \frac{[1+a e^{-\eps\pi^2t}\cos(\pi x)]
       [1-a e^{-\eps\pi^2(1-t)}\cos(\pi x)]}
      {1-\tfrac12 a^2e^{-\eps\pi^2}}.
\end{equation}

\begin{figure}[htbp]
  \centering
  \includegraphics[width=0.8\textwidth]{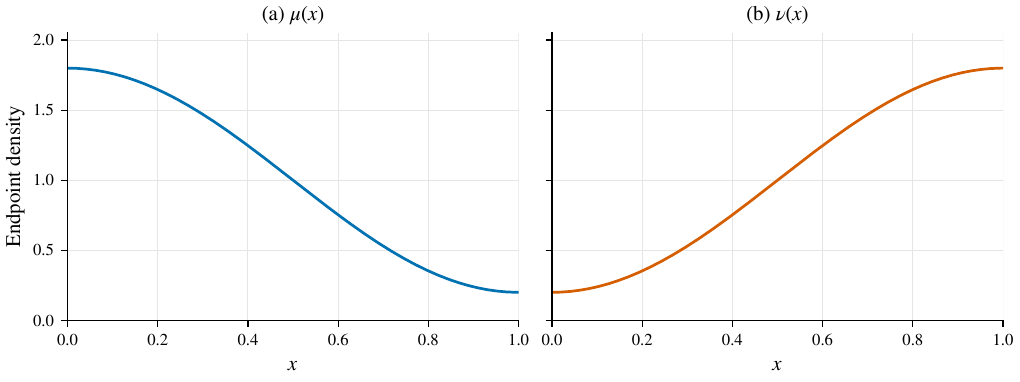}
  \caption{Cosine densities from \eqref{eq:1d-cosine-reference} at $\eps=1$, with amplitude $a=0.8$. (a) Initial density $\mu$; (b) Terminal density $\nu$.}
  \label{fig:1d-cosine-endpoints}
\end{figure}

The constant $Z$ normalizes the total mass. The prescribed endpoint densities are therefore
\begin{equation}\label{eq:1d-cosine-endpoint-factors}
 \mu=\chi_0\,\mathcal H_1\psi_1,\qquad
 \nu=(\mathcal H_1\chi_0)\,\psi_1.
\end{equation}
Thus $\chi_0$ and $\psi_1$ are not themselves $\mu$ and $\nu$. The corresponding momentum is $m^{\mathrm{ex}}=2\eps\chi_t\partial_x\psi_t$ by \eqref{eq:sb_potential_recovery}, and both formulas follow from the cosine eigenfunctions of the Neumann heat semigroup \cite[Chapter~1]{davies1989heat}. Unlike the fixed Gaussian endpoints, these densities depend on $\eps$. Figure~\ref{fig:1d-cosine-endpoints} shows the profiles at $\eps=1$.

\FloatBarrier
Table~\ref{tab:1d-cosine-grading} compares uniform and Chebyshev time grids at $\eps=0.1,1,10$ using the exact Neumann reference. The joint relative error and the maximum absolute density error are reported together, with separate refinement rates. For both the cosine and Gaussian comparisons in Tables~\ref{tab:1d-cosine-grading} and~\ref{tab:1d-gaussian-grading}, we use $\gamma=100$ at $\eps=0.1$ and $\gamma=1000$ at $\eps=1,10$, fixed across time grids and resolutions, with 20,000 LADMM iterations per run. One can see that as $\eps$ grows the $L^2$ error can no longer show second-order convergence while the Chebyshev points recover it and the magnitude of the error is smaller. The same trend is seen in the maximum density error. Another important thing to note is that regardless of whether second-order convergence is obtained, the value of the error grows as $\eps$ grows.

\begin{table}[htbp]
\centering
\small
\caption{Exact cosine convergence on uniform and Chebyshev time grids, $n_t=n_x=n$ obtained via LADMM with different penalty parameters $\gamma$. All runs use 20,000 iterations. $E_n=E_{q,b}$ is the relative joint error on the native staggered grids; $M_n=\max|q-q^{\mathrm{ref}}|$ is the maximum absolute density error at native density nodes. $p_E=\log_2(E_{128}/E_{256})$ and $p_M=\log_2(M_{128}/M_{256})$.}
\label{tab:1d-cosine-grading}
\setlength{\tabcolsep}{4pt}
\begin{tabular}{llrrrrrrr}\toprule
 & & & \multicolumn{3}{c}{Joint $L^2$ error} & \multicolumn{3}{c}{Density maximum error}\\
\cmidrule(lr){4-6}\cmidrule(lr){7-9}
$\eps$ & Time grid & $\gamma$ & $E_{128}$ & $E_{256}$ & $p_E$ & $M_{128}$ & $M_{256}$ & $p_M$\\\midrule
$0.1$ & Uniform & $100$ & $3.91\!\times\!10^{-5}$ & $9.78\!\times\!10^{-6}$ & $2.00$ & $8.24\!\times\!10^{-5}$ & $2.06\!\times\!10^{-5}$ & $2.00$\\
$0.1$ & Chebyshev & $100$ & $4.10\!\times\!10^{-5}$ & $1.02\!\times\!10^{-5}$ & $2.00$ & $8.67\!\times\!10^{-5}$ & $2.17\!\times\!10^{-5}$ & $2.00$\\
\addlinespace
$1$ & Uniform & $1000$ & $1.01\!\times\!10^{-3}$ & $2.59\!\times\!10^{-4}$ & $1.96$ & $9.48\!\times\!10^{-4}$ & $2.38\!\times\!10^{-4}$ & $1.99$\\
$1$ & Chebyshev & $1000$ & $2.44\!\times\!10^{-4}$ & $6.11\!\times\!10^{-5}$ & $2.00$ & $1.95\!\times\!10^{-4}$ & $4.88\!\times\!10^{-5}$ & $2.00$\\
\addlinespace
$10$ & Uniform & $1000$ & $8.73\!\times\!10^{-2}$ & $2.78\!\times\!10^{-2}$ & $1.65$ & $4.02\!\times\!10^{-2}$ & $1.55\!\times\!10^{-2}$ & $1.38$\\
$10$ & Chebyshev & $1000$ & $3.89\!\times\!10^{-3}$ & $9.76\!\times\!10^{-4}$ & $1.99$ & $2.26\!\times\!10^{-3}$ & $5.65\!\times\!10^{-4}$ & $2.00$\\
\bottomrule
\end{tabular}
\end{table}

\FloatBarrier
Table~\ref{tab:1d-sinkhorn} tests the original finite-difference Neumann Sinkhorn implementation \cite{cuturi2013sinkhorn,chen2016entropic} on the exact cosine problem at $\eps=0.1,1,10,100$. This scheme only has errors in space and is exact in time. The reference density and momentum are analytical. We use $n_t=n_x=n$ and the same Chebyshev time nodes, midpoints, and quadrature weights as the Chebyshev rows of Table~\ref{tab:1d-cosine-grading}. The joint errors use the weights in \eqref{eq:1d-state-error} and exhibit second-order spatial refinement for all four diffusion values. It can be seen that Sinkhorn is able to keep a clean second-order convergence for larger $\eps$ values than LADMM, the magnitude of the error is smaller, and the errors scale better as $\eps$ increases. Therefore, this justifies it as a good candidate to compare against for the larger values of $\eps$ when we do not have an exact solution to the SB problem with Neumann boundary conditions.

\begin{table}[htbp]
\centering
\small
\caption{Finite-difference Neumann Sinkhorn for the exact cosine bridge in \eqref{eq:1d-cosine-reference}, with amplitude $a=0.8$. $n_t=n_x=n$. Errors $E_n=E_{q,b}$ from \eqref{eq:1d-state-error} use the same Chebyshev time nodes, midpoints, and quadrature weights as the Chebyshev rows of Table~\ref{tab:1d-cosine-grading}. Both endpoint marginal $L^2$ residuals are below $10^{-13}$. $p=\log_2(E_{128}/E_{256})$.}
\label{tab:1d-sinkhorn}
\setlength{\tabcolsep}{4pt}
\begin{tabular}{lrrrrr}
\toprule
$\eps$ & $E_{32}$ & $E_{64}$ & $E_{128}$ & $E_{256}$ & $p$\\
\midrule
$0.1$ & $1.44\!\times\!10^{-4}$ & $3.61\!\times\!10^{-5}$ & $9.03\!\times\!10^{-6}$ & $2.26\!\times\!10^{-6}$ & 2.00\\
$1$ & $2.60\!\times\!10^{-4}$ & $6.51\!\times\!10^{-5}$ & $1.63\!\times\!10^{-5}$ & $4.07\!\times\!10^{-6}$ & 2.00\\
$10$ & $3.74\!\times\!10^{-4}$ & $9.33\!\times\!10^{-5}$ & $2.33\!\times\!10^{-5}$ & $5.84\!\times\!10^{-6}$ & 2.00\\
$100$ & $5.47\!\times\!10^{-4}$ & $1.05\!\times\!10^{-4}$ & $2.50\!\times\!10^{-5}$ & $6.23\!\times\!10^{-6}$ & 2.00\\
\bottomrule
\end{tabular}
\end{table}

\FloatBarrier
Therefore, we go back to the Gaussian example knowing that the larger values of $\eps$ will need a non-uniform time grid.  Table~\ref{tab:1d-gaussian-grading} gives the corresponding comparison for the SB problem between Gaussians, using Sinkhorn as the reference solution. The maximum error records localized density discrepancies alongside the integrated joint error. These fixed-budget measurements do not certify optimization convergence. At $\eps=10$, the finest Chebyshev rates remain $1.65$ for $E_n$ and $0.78$ for $M_n$, below second order within this budget.

\begin{table}[htbp]
\centering
\small
\caption{Gaussian convergence on uniform and Chebyshev time grids $n_t=n_x=n$ via LADMM. $E_n=E_{q,b}$ is the relative joint error on the staggered grids; $M_n=\max|q-q^{\mathrm{ref}}|$ is the maximum absolute density error on the staggered grid as well. $p_E=\log_2(E_{128}/E_{256})$ and $p_M=\log_2(M_{128}/M_{256})$. All runs use 20,000 iterations.}
\label{tab:1d-gaussian-grading}
\setlength{\tabcolsep}{4pt}
\begin{tabular}{llrrrrrrr}\toprule
 & & & \multicolumn{3}{c}{Joint $L^2$ error} & \multicolumn{3}{c}{Density maximum error}\\
\cmidrule(lr){4-6}\cmidrule(lr){7-9}
$\eps$ & Time grid & $\gamma$ & $E_{128}$ & $E_{256}$ & $p_E$ & $M_{128}$ & $M_{256}$ & $p_M$\\\midrule
$0.1$ & Uniform & $100$ & $2.12\!\times\!10^{-2}$ & $5.92\!\times\!10^{-3}$ & $1.84$ & $9.68\!\times\!10^{-2}$ & $2.33\!\times\!10^{-2}$ & $2.06$\\
$0.1$ & Chebyshev & $100$ & $1.11\!\times\!10^{-3}$ & $2.79\!\times\!10^{-4}$ & $2.00$ & $5.03\!\times\!10^{-3}$ & $1.26\!\times\!10^{-3}$ & $1.99$\\
\addlinespace
$1$ & Uniform & $1000$ & $7.78\!\times\!10^{-1}$ & $3.58\!\times\!10^{-1}$ & $1.12$ & $3.34\!\times\!10^{-1}$ & $2.97\!\times\!10^{-1}$ & $0.17$\\
$1$ & Chebyshev & $1000$ & $1.62\!\times\!10^{-2}$ & $4.07\!\times\!10^{-3}$ & $1.99$ & $8.05\!\times\!10^{-2}$ & $2.07\!\times\!10^{-2}$ & $1.96$\\
\addlinespace
$10$ & Uniform & $1000$ & $8.34\!\times\!10^{0}$ & $4.17\!\times\!10^{0}$ & $1.00$ & $1.49\!\times\!10^{0}$ & $1.22\!\times\!10^{0}$ & $0.29$\\
$10$ & Chebyshev & $1000$ & $1.43\!\times\!10^{-1}$ & $4.54\!\times\!10^{-2}$ & $1.65$ & $3.59\!\times\!10^{-1}$ & $2.09\!\times\!10^{-1}$ & $0.78$\\
\bottomrule
\end{tabular}
\end{table}

\FloatBarrier
\subsubsection{Unbalanced validation}
\label{sec:1d-unbalanced}

Later on for the 3D examples, we will need to use a variation of the SB problem where we allow mass to be created and destroyed through sources. For this we follow the formulation in Section~\ref{sec:unbalanced_formulation}. Since the balanced version of the code is already verified, we first test the addition of the source term. Spatially constant densities $\mu=1$ and $\nu=2$ give an exact pure-reaction solution,
\begin{equation}\label{eq:1d-pure-reaction}
 \begin{aligned}
 \rho(t,x)&=[1+(\sqrt{2}-1)t]^2,\qquad m(t,x)=0,\\
 s(t,x)&=2\delta(\sqrt{2}-1)[1+(\sqrt{2}-1)t].
 \end{aligned}
\end{equation}
There is no spatial transport or diffusion in this case. We fix $n_x=8$, set $\eps=0.01$ and $\delta=0.3$, and refine the time grid to see that second-order convergence is obtained in Table~\ref{tab:1d-unbalanced}.

The second example combines transport and reaction, but has no analytical solution. The initial and terminal densities are Gaussians with means $0.35$ and $0.60$, common standard deviation $0.06$, and masses $1$ and $1.5$, respectively. We use $\eps=0.01$ and $\delta=0.4$. The numerical reference is computed on a uniform $512\times512$ space--time grid using $\gamma=1$ and 20,000 iterations. Table~\ref{tab:1d-unbalanced} shows a finest observed rate of $2.09$ for the moving Gaussian. The reference density is restricted to nested time nodes, with spatial cosine-series evaluation at coarse cell centers. Reference momentum uses nested spatial faces and cubic evaluation at coarse time midpoints; the source uses cubic time evaluation and the spatial cosine series. The reference refinement and interpolation checks accompany the table data.

\begin{table}[htbp]
\centering
\small
\caption{Unbalanced error $E_{q,(b,s)}$ from Section~\ref{sec:results_1d} on uniform grids, with stored scaled source $s$ and $\eps=0.01$ via LADMM with penalty parameter $\gamma=1$. Pure reaction: $\mu=1$, $\nu=2$, $\delta=0.3$, exact solution \eqref{eq:1d-pure-reaction}; only time is refined. Moving Gaussian: endpoint means $0.35,0.60$, standard deviation $0.06$, masses $1,1.5$, and $\delta=0.4$; space and time are refined together. $p$ uses successive rows in each block. The numerical reference uses the same ETD solver with $n_t=n_x=512$, $\gamma=1$, and 20,000 iterations.}
\label{tab:1d-unbalanced}
\setlength{\tabcolsep}{4pt}
\begin{tabular}{rrrrrr}
\toprule
$n_t$ & $n_x$ & $E_{q,(b,s)}$ & $p$ & $\gamma$ & Iterations\\
\midrule
\multicolumn{6}{l}{\emph{Pure reaction: exact reference}}\\
16 & 8 & $1.00\!\times\!10^{-5}$ & -- & 1 & 5,000\\
32 & 8 & $2.51\!\times\!10^{-6}$ & 2.00 & 1 & 5,000\\
64 & 8 & $6.27\!\times\!10^{-7}$ & 2.00 & 1 & 5,000\\
128 & 8 & $1.57\!\times\!10^{-7}$ & 2.00 & 1 & 5,000\\
256 & 8 & $3.92\!\times\!10^{-8}$ & 2.00 & 1 & 5,000\\
\addlinespace
\multicolumn{6}{l}{\emph{Moving Gaussian: numerical reference}}\\
16 & 16 & $7.81\!\times\!10^{-2}$ & -- & 1 & 20,000\\
32 & 32 & $1.67\!\times\!10^{-2}$ & 2.22 & 1 & 20,000\\
64 & 64 & $3.86\!\times\!10^{-3}$ & 2.12 & 1 & 20,000\\
128 & 128 & $9.03\!\times\!10^{-4}$ & 2.09 & 1 & 20,000\\
\addlinespace
\bottomrule
\end{tabular}
\par\smallskip
\end{table}

\begin{figure}[!htbp]
  \centering
  \includegraphics[width=0.9\textwidth]{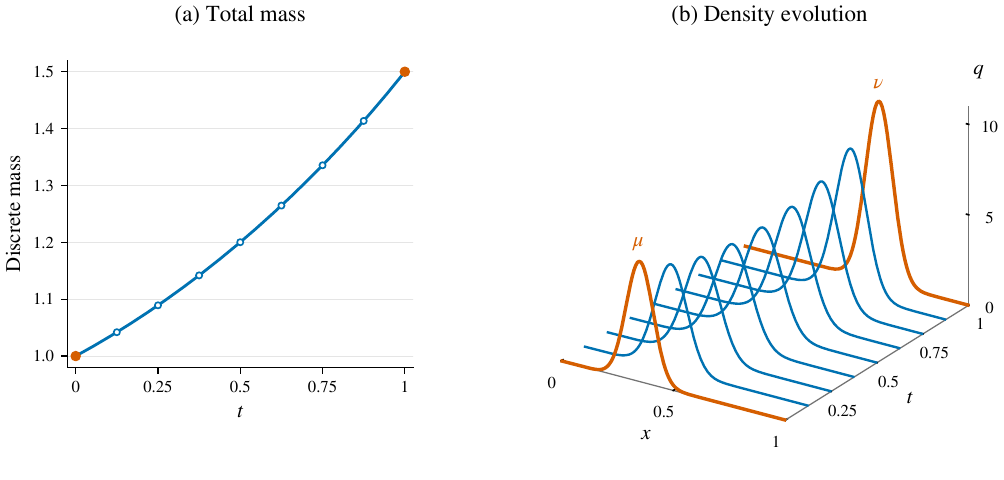}
  \caption{Moving unequal-mass Gaussian bridge. (a) Discrete mass $\Delta x\sum_{i=1}^{n_x}q_{i,j}$, with $\Delta x=1/n_x$, at all saved density time nodes; markers identify the times plotted in the density evolution to the right. (b) Evolution of the staggered density $q$, with $\mu$ and $\nu$ highlighted in orange. Both panels show the numerical solution; lines connect saved grid values without temporal reconstruction. Parameters in the model were $\eps=0.01$, and reaction scale $\delta=0.4$. Solution obtained from 20,000 iterations of LADMM on a uniform grid with $n_t=n_x=128$, and $\gamma=1$.}
  \label{fig:1d-unbalanced-evolution}
\end{figure}

\FloatBarrier
Figure~\ref{fig:1d-unbalanced-evolution} shows the change in total mass and how the dynamics of the unbalanced problem differ from the balanced one.

\subsection{2D results}
\label{sec:results_2d}

The following two-dimensional experiments were computed on a GPU server with one NVIDIA A100 containing 80\,GB of memory. We test multidimensional effects such as rotation and move away from initial and terminal densities that are Gaussian mixtures on $\Omega=[0,1]^2$, with $t\in[0,1]$. The grids have $n_1=n_2=n$ cells in each spatial direction and $n_t=n$ uniform time intervals, so $N_x=n^2$. Both examples use reflecting walls, the ETD projection in Algorithm~\ref{alg:proj_Ceh_etd}, $\gamma=0.1$, $\tau=0.101$, and double precision. All reported states and errors are taken after 20,000 LADMM iterations. Table~\ref{tab:2d-timings} lists the corresponding solver wall times.

\begin{table}[!htbp]
  \centering
  \small
  \captionsetup{position=top,skip=6pt}
  \caption{Solver wall times for 20,000 iterations of LADMM on uniform grids with $\gamma=0.1$ and $\tau=0.101$. The rotated Gaussian and cross examples use $\varepsilon=10^{-3}$ and $10^{-2}$, respectively.}
  \label{tab:2d-timings}
  \setlength{\tabcolsep}{9pt}
  \begin{tabular}{rrrr}
  \toprule
  Spatial grid & $n_t$ & Gaussian (s) & Cross (s) \\
  \midrule
  $64^2$ & $64$ & $13.0$ & $13.2$ \\
  $128^2$ & $128$ & $49.4$ & $49.5$ \\
  $256^2$ & $256$ & $352.4$ & $352.3$ \\
  \bottomrule
  \end{tabular}
  \par\vspace{-12pt}
\end{table}

For the rotated Gaussian, $\eps=10^{-3}$, the endpoint means are $(0.35,0.35)$ and $(0.65,0.65)$, and the covariances are $\Sigma_0=\operatorname{diag}(0.07^2,0.03^2)$ and $\Sigma_1=R_{\pi/3}\Sigma_0R_{\pi/3}^T$, where $R_{\pi/3}$ is the rotation by $60^\circ$. We compare with the analytical Gaussian bridge \cite{bunne2023gaussian}. The second example uses $\eps=10^{-2}$ and a smoothed cross that evolves into two lobes. The endpoint densities and the reference solution are built by following the construction of \cite{gushchin2023building}. Both references are evaluated independently of LADMM.

\begin{figure}[!htbp]
  \centering
  \includegraphics[width=\textwidth]{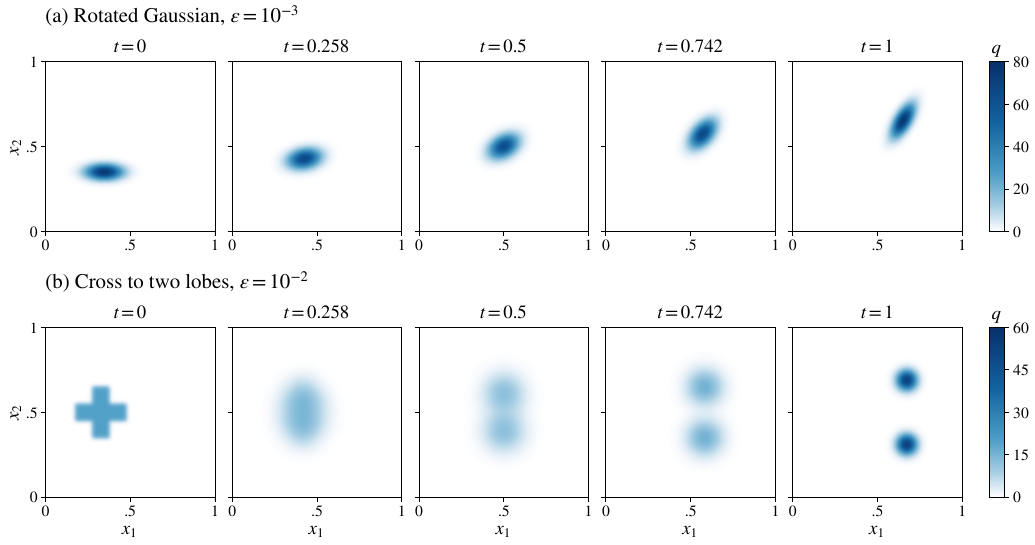}
  \input{figures/2d/01_evolution.caption.tex}
  \label{fig:2d-evolution}
\end{figure}

Figure~\ref{fig:2d-evolution} shows the $128^2$ density evolution. Table~\ref{tab:2d-refinement} extends the joint error $E_{q,b}$ in \eqref{eq:1d-state-error} to $b=(b_1,b_2)$, using interior momentum faces and including the prescribed density endpoints with half temporal weights. For both experiments, second-order convergence is maintained as the last refinement rates are 2.02 and 1.99, respectively.

\begin{table}[!htbp]
  \centering
  \small
  \caption{Joint staggered density--momentum refinement after 20,000 iterations for the two 2D examples, with $n_t=n_1=n_2=n$, $\gamma=0.1$, $\tau=0.101$, uniform time grids, and double precision. Here $E_n=E_{q,b}$ combines density and both momentum components, and $p=\log_2(E_{128}/E_{256})$. References are the analytical Gaussian bridge and the quadrature-based heat-factor construction for the cross.}
  \label{tab:2d-refinement}
  \setlength{\tabcolsep}{5pt}
  \begin{tabular}{llrrrr}
\toprule
Example & $\varepsilon$ & $E_{64}$ & $E_{128}$ & $E_{256}$ & $p$\\
\midrule
Rotated Gaussian & $10^{-3}$ & $2.25\!\times\!10^{-2}$ & $5.39\!\times\!10^{-3}$ & $1.33\!\times\!10^{-3}$ & 2.02\\
Cross to two lobes & $10^{-2}$ & $7.65\!\times\!10^{-3}$ & $1.80\!\times\!10^{-3}$ & $4.52\!\times\!10^{-4}$ & 1.99\\
\bottomrule
\end{tabular}

  \par\smallskip
\end{table}

\subsection{3D results}
\label{sec:results_3d}

In three dimensions, we consider two applications: modeling the closing of lids in chaperonin between Cryogenic Electron Microscopy (Cryo-EM) frames \cite{zhang2010mechanism} and the transport and source fields between rat-brain DCE-MRI frames \cite{chen2024unbalanced}. Both examples use a rescaled domain $\Omega=[0,1]^3$, reflecting walls, and the tensor-product ETD projection; each interpolation interval is rescaled to $t\in[0,1]$. Both experiments were computed using JAX on a single GPU per solve. The rat-brain example used an NVIDIA A100 80 GB PCIe GPU, while the Cryo-EM example used an NVIDIA GH200 with 96 GB. The Cryo-EM computation used mixed double/single (FP64/FP32) precision, and the rat-brain computations used double precision (FP64). Table~\ref{tab:3d_costs} summarizes the grids, arithmetic precision, and solver runtimes. Timings include just-in-time (JIT) compilation and solver diagnostics, excluding preprocessing, file output, and visualization. In order to mitigate memory costs, the solver was attempted in single precision FP32. However, that proved to be unstable, so mixed precision was used instead. The staggered variables, projection arithmetic, and kinetic energy proximal operator use double precision, FP64, while the collocated variables are stored in FP32. This proves to be stable and provides memory savings. JIT was used in order to mitigate the number of GPU kernel launches per iteration and reduce the CPU--GPU synchronization by allowing several LADMM iterations to run inside compiled code, with the CPU retrieving diagnostics and checking convergence only after each batch.

\begin{table}[!htbp]
  \centering
  \small
  \captionsetup{position=top,skip=6pt}
  \caption{Hardware and solver wall times for the 3D examples. Each solve uses one NVIDIA GPU, 64 uniform time intervals, and 20,000 LADMM iterations. Rat-brain runtimes are per link across the 14-link chain.}
  \label{tab:3d-timings}
  \label{tab:3d_costs}
  \setlength{\tabcolsep}{5pt}
  \begin{tabular}{llrlr}
  \toprule
  Example & GPU & Space--time grid & Precision & Time (min) \\
  \midrule
  Cryo-EM & GH200 96\,GB & $64\times 144^3$ & Mixed & 31.9 \\
  Rat brain & A100 80\,GB & $64\times 106^3$ & FP64 & 35.05--35.48 \\
  \bottomrule
  \end{tabular}
  \par\vspace{-8pt}
\end{table}

\FloatBarrier

\subsubsection{Cryo-EM: chaperonin illustration}

\begin{figure}[!htbp]
  \centering
  \includegraphics[width=\textwidth]{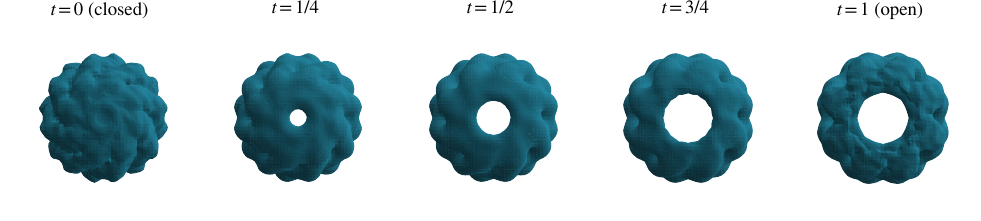}
  \input{figures/3d/01_cryoem_evolution.caption.tex}
  \label{fig:cryoem-evolution}
\end{figure}

In structural biology, protein folding is a necessary mechanism for the survival and proper function of cells. Therefore, a lack of this mechanism can contribute to diseases such as heart disease. In these simulations we will be looking at Group II chaperonins found in eukaryotes and archaea which assist in this protein folding mechanism. The experimental technique Cryo-EM can be used to obtain snapshots of these chaperonins in the open and closed states seen at the beginning and end of Figure~\ref{fig:cryoem-evolution}. However, the interest is in understanding how the lid transitions from this open to closed state. Experiments cannot achieve the resolution necessary to capture it, so it needs to be modeled computationally, and \cite{ecoffet2020morphot} proposed to model this with entropic optimal transport. Figure~\ref{fig:cryoem-evolution} illustrates a possible dynamic from the open to the closed state of Mm-cpn (found in the archaeon \emph{Methanococcus maripaludis}), using the maps EMD-5139 and EMD-5137 \cite{zhang2010mechanism}. Here $t$ parameterizes the interpolation; no measured intermediate structure is used as a reference.

\subsubsection{Rat-brain DCE-MRI: transport and sources}
\label{sec:rat-brain}

Another application is to model fluid flows in the glymphatic system of rat brains. We will be using a similar data-driven approach found in \cite{chen2024unbalanced, chen2023visualizing, koundal2020optimal, elkin2018glymphvis}. DCE-MRI data provides many snapshots across time. One can then pair those snapshots in time and, for each pair, solve an unbalanced \cite{chen2024unbalanced} or balanced SB problem \cite{koundal2020optimal,chen2023visualizing} to model the flows in the rat brain. This is why it is called a data-driven approach. In \cite{chen2023visualizing}, the unbalanced approach is stated to model the flows better since at the beginning of the DCE-MRI glymphatic tracers are placed and they contribute to the changing of intensity measured (i.e., the change in mass). However, this is still largely a modeling problem since many mechanisms such as where the sources should be active are largely unknown \cite{chen2024unbalanced}.

\begin{figure}[!htbp]
  \centering
  \includegraphics[width=0.90\textwidth]{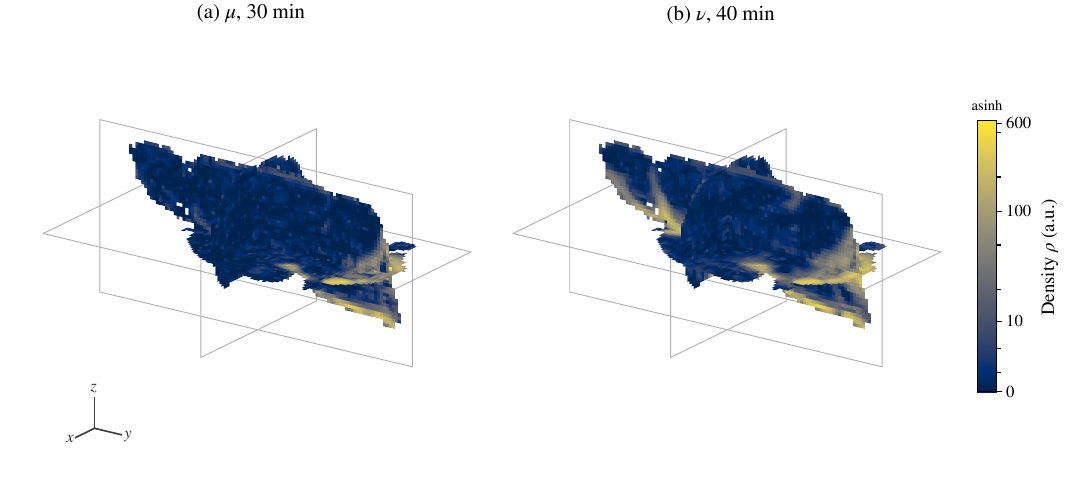}
  \input{figures/3d/rat/01_rat_endpoints_3d.caption.tex}
  \label{fig:rat-endpoints}
\end{figure}

We apply the unbalanced formulation \eqref{eq:FP_set} to the C1217 rat-brain DCE-MRI data used in \cite{chen2024unbalanced}. The experiment connects 15 preprocessed measured frames, from 30 to 170 minutes after injection of the tracer, through 14 consecutive 10-minute intervals, which we call links. The initial and terminal densities retain their measured intensity differences, so their masses can change between frames. Figure~\ref{fig:rat-endpoints} shows the first pair of densities. The brain mask restricts the displayed region; the source is allowed throughout the computational box.

Each link uses a $106^3$ spatial grid, $n_t=64$ uniform time intervals, $\eps=7.11997\times10^{-7}$, $\delta=100/106$, $\gamma=0.1$, $\tau=0.101$, and 20,000 LADMM iterations. From Table~\ref{tab:3d_costs}, we see that each link takes around 35 minutes to complete, so if it is not done in parallel, it takes about 8 hours to compute the whole flow across the 14 links.

\begin{figure}[!htbp]
  \centering
  \includegraphics[width=\textwidth]{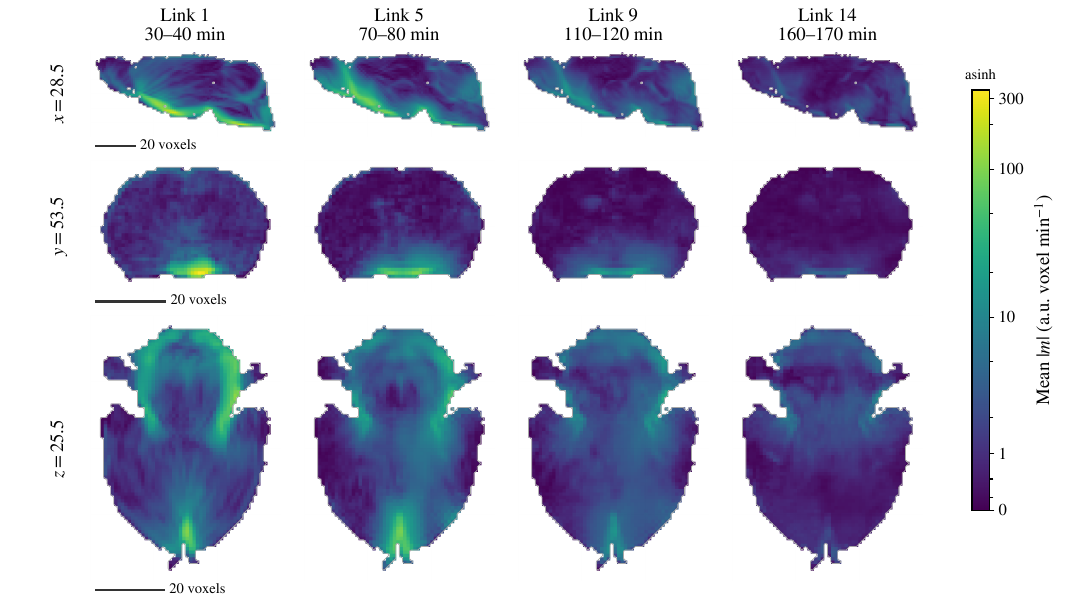}
  \input{figures/3d/rat/03_rat_momentum_slices.caption.tex}
  \label{fig:rat-momentum}
\end{figure}

\begin{figure}[!htbp]
  \centering
  \includegraphics[width=\textwidth]{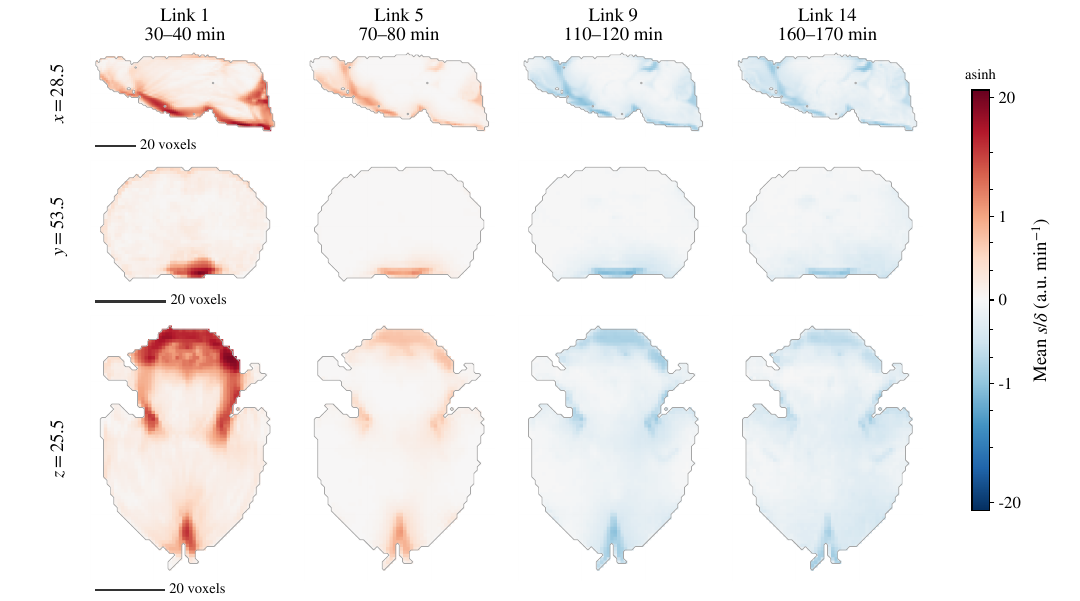}
  \input{figures/3d/rat/04_rat_source_slices.caption.tex}
  \label{fig:rat-source}
\end{figure}

Figures~\ref{fig:rat-momentum} and~\ref{fig:rat-source} show the time-averaged momentum magnitude and signed source density for links 1, 5, 9, and 14. We average the 64 saved collocated time samples within each link, without temporal interpolation or additional smoothing. For momentum, the vector norm is taken before averaging to obtain $\overline{|m|}$. For the source, we average the additive term $s/\delta$ from \eqref{eq:FP_set} and restore intensity and time units, giving the displayed field $\overline{s/\delta}$. Red indicates addition and blue removal. A shared inverse-hyperbolic-sine (asinh) color scale for each quantity spans its full range across all 14 links, with color-bar labels in the original units.

The selected slices show stronger momentum in the early intervals and a change from predominantly positive to negative sources later in the chain. These are inferred fields between measured endpoints; no measured velocity or source field is available for a quantitative accuracy comparison.

\section{Conclusion}
\label{sec:conclusion}

In this paper, we provided an efficient GPU implementation of LADMM for the dynamic formulation of the Schr\"{o}dinger bridge problem with Neumann boundary conditions. This was done by extending the proximal approach of \cite{papadakis2014optimal} for optimal transport: we first discretize on a staggered grid and then optimize, and ETD is used in time so that the diffusion is integrated exactly over each time interval. On uniform grids, the projection to the discrete Fokker--Planck equation reduces to spatial and temporal DCTs with the addition of a rank-two correction, and the discretization recovers the discretization of the OT problem as $\eps\to0$. The same framework extends to the unbalanced SB problem and to non-uniform grids in time, where the projection involves a DCT in space followed by a tridiagonal solve.

The one-dimensional results show that the algorithm runs stably for small values of $\eps$ and retains second-order convergence as $\eps$ tends to zero, including the OT case $\eps=0$. As $\eps$ grows and diffusion becomes stronger, the time scales near $t=0,1$ become faster and second-order convergence could not be recovered on uniform grids. The non-uniform grid containing the Chebyshev nodes in time is able to retain second-order accuracy for larger values of $\eps$, but does not solve the problem for arbitrarily large values of $\eps$. The two-dimensional results show that second-order convergence is maintained in multiple dimensions, and the three-dimensional results show that the implementation can be applied to real problems in structural biology and medical imaging with a reasonable runtime.

\section*{Acknowledgments}
Y. Gao was partially supported by NSF DMS-2440651. This work used DeltaAI at the National Center for Supercomputing Applications (NCSA) through allocation MTH260013 from the Advanced Cyberinfrastructure Coordination Ecosystem: Services \& Support (ACCESS) program, which is supported by U.S. National Science Foundation grants \#2138259, \#2138286, \#2138307, \#2137603, and \#2138296.

\section*{Use of AI-assisted technologies}
The authors have used generative AI tools such as ChatGPT and Claude to assist mathematical discussions, algorithm implementations and drafting the manuscript. After using AI tools, the authors have carefully reviewed, edited and polished the manuscript, and take full responsibility for the content.

\section*{Appendix}
\appendix 

\section{Loss of the projection property after optimizing first}\label{appendix:projection_problem}

We explain why, for $\eps>0$, discretizing the continuous projection formula (optimize-then-discretize) does not in general give the orthogonal projection onto the discrete constraint set (discretize-then-optimize). We use the uniform grid of Section~\ref{sec:grids_operators}, where adjoints are transposes.

\paragraph{Optimal transport:}
On the staggered grid, the gradient $-\mathcal D_i^T$ is the exact adjoint of the divergence $\mathcal D_i$, and likewise for $D_t$ in time. The normal operator \eqref{eq:ot_normal_operator} of the discrete projection,
\[
 \mathcal L\mathcal L^T=K_t\otimes I_{N_x}+I_{n_t}\otimes K_x,
\]
is therefore an exact factorization of the standard cell-centered Neumann Laplacian in space--time. The continuous projection onto the continuity equation requires the multiplier equation $-\partial_{tt}\phi-\Delta\phi=f$ with homogeneous Neumann conditions in space and time, and its standard discretization is this same matrix, including the first and last rows of $K_t$ and $K_x$, which carry the boundary conditions. The two approaches thus coincide; this is the setting of \cite{papadakis2014optimal,yu2024fast}.

\paragraph{Centered discretization with diffusion:}
The constraint is enforced at the temporal midpoints, while $q$ lies at the time nodes. A centered discretization of $\eps\Delta\rho$ must therefore average $q$ in time, which gives the constraint operator
\begin{equation}\label{eq:centered_fp_operator}
 \mathcal B_\eps=\bigl[\,D_t\otimes I_{N_x}+\eps A_t\otimes K_x\quad
 I_{n_t}\otimes\mathcal D_1\quad\cdots\quad I_{n_t}\otimes\mathcal D_d\,\bigr],
 \qquad K_x=\sum_{i=1}^d\mathcal D_i\mathcal D_i^T,
\end{equation}
acting on $x=(q,b)^T\in X$, with the endpoint values collected in a right-hand side $c$. The orthogonal projection onto $\{x:\mathcal B_\eps x=c\}$ is $x-\mathcal B_\eps^Tw$, where $\mathcal B_\eps\mathcal B_\eps^Tw=\mathcal B_\eps x-c$. Hence the projection is determined by the normal operator $\mathcal B_\eps\mathcal B_\eps^T$. The spatial DCT separates it into one temporal matrix for each eigenvalue $\lambda_\ell$ of $K_x$,
\begin{equation}\label{eq:centered_mode_matrix}
 N_\ell=(D_t+\eps\lambda_\ell A_t)(D_t+\eps\lambda_\ell A_t)^T+\lambda_\ell I_{n_t}.
\end{equation}
A direct computation with the matrices \eqref{eq:prelim_1d_matrices} gives
\[
 A_tD_t^T+D_tA_t^T=\frac1{\Delta t}\bigl(e_1e_1^T-e_{n_t}e_{n_t}^T\bigr),
 \qquad
 A_tA_t^T=I_{n_t}-\frac{\Delta t^2}4K_t-\frac12\bigl(e_1e_1^T+e_{n_t}e_{n_t}^T\bigr),
\]
so that
\begin{equation}\label{eq:centered_mode_expanded}
 N_\ell=\Bigl(1-\frac{\eps^2\lambda_\ell^2\Delta t^2}4\Bigr)K_t
   +\bigl(\lambda_\ell+\eps^2\lambda_\ell^2\bigr)I_{n_t}
   +\frac{\eps\lambda_\ell}{\Delta t}\bigl(e_1e_1^T-e_{n_t}e_{n_t}^T\bigr)
   -\frac{\eps^2\lambda_\ell^2}2\bigl(e_1e_1^T+e_{n_t}e_{n_t}^T\bigr).
\end{equation}

\paragraph{Comparison with the continuous multiplier equation:}
The continuous constraint operator $(\rho,m)\mapsto\partial_t\rho-\eps\Delta\rho+\nabla\cdot m$ has formal adjoint $\phi\mapsto(-\partial_t\phi-\eps\Delta\phi,\,-\nabla\phi)$. Since $\partial_t$ and $\Delta$ commute, the cross terms cancel and the multiplier solves
\begin{equation}\label{eq:continuous_multiplier}
 -\partial_{tt}\phi-\Delta\phi+\eps^2\Delta^2\phi=f.
\end{equation}
Because the density is prescribed at $t=0,1$, its correction vanishes there, which gives the temporal boundary conditions $\partial_t\phi+\eps\Delta\phi=0$ instead of $\partial_t\phi=0$. For the spatial mode $\ell$, with $-\Delta$ replaced by $\lambda_\ell$, discretizing \eqref{eq:continuous_multiplier} independently with the standard second difference in time gives
\[
 \widetilde N_\ell=K_t+\bigl(\lambda_\ell+\eps^2\lambda_\ell^2\bigr)I_{n_t}
 +\text{(boundary rows)}.
\]
Comparing with \eqref{eq:centered_mode_expanded}, there are two differences. In the interior rows, $N_\ell-\widetilde N_\ell=-\tfrac14\eps^2\lambda_\ell^2\Delta t^2K_t$. This term comes from $A_tA_t^T\neq I_{n_t}$: averaging in time and then averaging back is not the identity. It is formally of second order, but its size relative to $K_t$ is $(\eps\lambda_\ell\Delta t/2)^2$, which is not small for the high spatial modes unless $\eps\Delta t\lesssim\Delta x^2$. In the first and last rows, $N_\ell$ contains the specific entries of \eqref{eq:centered_mode_expanded}. The cross terms cancel in the interior, as in the continuous case, but not at the boundary, and these entries are the discrete form of the condition $\partial_t\phi+\eps\Delta\phi=0$. An independent discretization of this condition does not in general reproduce them.

\paragraph{Consequence:}
Let $\widetilde N$ be any matrix used in place of $\mathcal B_\eps\mathcal B_\eps^T$, and $\widetilde P(x)=x-\mathcal B_\eps^T\widetilde N^{-1}(\mathcal B_\eps x-c)$. Then
\[
 \mathcal B_\eps\widetilde P(x)-c
 =\bigl(I-\mathcal B_\eps\mathcal B_\eps^T\widetilde N^{-1}\bigr)(\mathcal B_\eps x-c).
\]
If $\widetilde N\neq\mathcal B_\eps\mathcal B_\eps^T$, the output does not satisfy the discrete constraint in general, so $\widetilde P$ is not idempotent and is not the orthogonal projection. This holds at a fixed grid. It does not prevent $\widetilde P$ from converging to the continuous projection under refinement, since both matrices are consistent with \eqref{eq:continuous_multiplier}. Note also that the discrete adjoint relation between gradient and divergence holds for every $\eps$. What is lost is the stronger property that the product of the discrete operators equals the chosen discretization of the product of the continuous ones.

The mismatch is not unavoidable. If the optimality system is discretized in its factored first-order form, with $-\partial_t\phi-\eps\Delta\phi$ represented by $(D_t\otimes I_{N_x}+\eps A_t\otimes K_x)^T$, then the temporal averaging and the boundary rows are inherited and $\mathcal B_\eps\mathcal B_\eps^T$ is recovered. This is the same as discretizing first. For $\eps=0$ the matrix $A_t$ no longer appears, $N_\ell=K_t+\lambda_\ell I_{n_t}=\widetilde N_\ell$, and the two approaches agree, as in the first paragraph. The mismatch is therefore caused by the temporal averaging that the centered diffusion term requires, and not by diffusion alone.

\section{Tridiagonal projection formulas}
\label{appendix:etd_tridiagonal}

\subsection{Tridiagonal systems on a non-uniform temporal grid}
\label{sec:nonuniform_tridiagonal}
We give the details of the temporal systems \eqref{eq:nu_mode_matrix} of Section~\ref{sec:non-uniform grid}, using the notation \eqref{eq:nu_steps}--\eqref{eq:nu_time_difference}. Multiplying out $D_{t,\ell}\overline H_t^{-1}D_{t,\ell}^T$ and adding the diagonal momentum term, the nonzero entries of $M_\ell\in\R^{n_t\times n_t}$ are
\begin{equation}\label{eq:nu_tridiagonal_entries}
 \begin{aligned}
 (M_\ell)_{j,j}&=\frac1{\Delta t_j^2}
   \left(\frac{\theta_{\ell,j}^2}{\overline{\Delta t}_{j-1}}+\frac1{\overline{\Delta t}_j}\right)
   +\frac{\phi_{\ell,j}^2\lambda_\ell}{\Delta t_j},&&1\leq j\leq n_t,\\
 (M_\ell)_{j,j+1}=(M_\ell)_{j+1,j}
   &=-\frac{\theta_{\ell,j+1}}{\Delta t_j\,\Delta t_{j+1}\,\overline{\Delta t}_j},&&1\leq j<n_t,
 \end{aligned}
\end{equation}
with the convention $1/\overline{\Delta t}_0=1/\overline{\Delta t}_{n_t}=0$, which removes the first term in the first row and the second term in the last row. On a uniform grid, $\Delta t_j=\overline{\Delta t}_j=\Delta t$ and $\theta_{\ell,j}=\theta_\ell$, so $\Delta t\,M_\ell$ has off-diagonal entries $-\theta_\ell/\Delta t^2$, interior diagonal entries $(1+\theta_\ell^2)/\Delta t^2+\phi_\ell^2\lambda_\ell$, and first and last diagonal entries $1/\Delta t^2+\phi_\ell^2\lambda_\ell$ and $\theta_\ell^2/\Delta t^2+\phi_\ell^2\lambda_\ell$. This is the matrix in \eqref{eq:etd_mode_matrix}, so the following lemma also covers the uniform grid.

\begin{lemma}\label{lem:nu_tridiagonal}
Let $0=t_0<t_1<\cdots<t_{n_t}=1$ be any temporal grid and let $\eps\geq0$. For every non-constant spatial mode $\ell>1$, the matrix $M_\ell$ in \eqref{eq:nu_mode_matrix} is a symmetric positive definite M-matrix, and
\[
 \lambda_{\min}(M_\ell)\geq\lambda_\ell\min_{1\leq j\leq n_t}\frac{\phi_{\ell,j}^2}{\Delta t_j}>0.
\]
\end{lemma}
\begin{proof}
Symmetry follows from \eqref{eq:nu_mode_matrix}, since $\overline H_t$, $H_t$, and $\Phi_{t,\ell}$ are diagonal. The off-diagonal entries in \eqref{eq:nu_tridiagonal_entries} are negative because $\theta_{\ell,j}>0$ and $\Delta t_j,\overline{\Delta t}_j>0$. For every $v\in\R^{n_t}$,
\[
  v^TM_\ell v=\bigl\|\overline H_t^{-1/2}D_{t,\ell}^Tv\bigr\|_2^2
       +\lambda_\ell\sum_{j=1}^{n_t}\frac{\phi_{\ell,j}^2}{\Delta t_j}v_j^2
  \geq\lambda_\ell\min_{1\leq j\leq n_t}\frac{\phi_{\ell,j}^2}{\Delta t_j}\,\|v\|_2^2.
\]
Since $\lambda_\ell>0$ for $\ell>1$ and $\phi_{\ell,j}>0$, this proves positive definiteness and the bound on $\lambda_{\min}(M_\ell)$. Hence $M_\ell$ is a Stieltjes matrix, equivalently a symmetric positive definite M-matrix.
\end{proof}

Consequently, Gaussian elimination without pivoting, that is, the Thomas algorithm, is stable for every $M_\ell$ with $\ell>1$ \cite{higham2002accuracy}. It solves each system in $\mathcal O(n_t)$ operations. The matrices depend only on the grid and on $\eps$, so the elimination factors are computed once and reused in every projection. Unlike the temporal DCT of Algorithm~\ref{alg:proj_Ceh_etd}, the elimination has a sequential dependency along time; it is batched over the spatial modes.

\paragraph{Constant spatial mode:}
For $\ell=1$ we have $\lambda_1=0$ and $\theta_{1,j}=\phi_{1,j}=1$, so $M_1=D_t\overline H_t^{-1}D_t^T$ with $D_t=H_t^{-1}D(n_t,1)$. The equation $D_t^Tv=0$ reads $v_j/\Delta t_j=v_{j+1}/\Delta t_{j+1}$ for $1\leq j<n_t$. Therefore
\[
 \ker M_1=\ker D_t^T=\operatorname{span}\{H_t\mathbf1_{n_t}\},
\]
which replaces the constant temporal vector of the uniform grid. Multiplying the first mode of \eqref{eq:nu_etd_update} by $\Delta t_j$ and summing over $j$, the density terms telescope. Since $\hat g_{1,j-1/2}=0$ by the zero boundary momentum, the residual $\hat f_1$ satisfies
\[
 \mathbf1_{n_t}^TH_t\hat f_1=\hat\nu_1-\hat\mu_1
 =\frac1{\sqrt{n_x}}\,\mathbf1_{n_x}^T(\nu-\mu).
\]
Thus the system $M_1\hat w_1=\hat f_1$ is compatible exactly when the endpoint masses are equal. Together with Lemma~\ref{lem:nu_tridiagonal}, which makes the modes $\ell>1$ uniquely solvable for any right-hand side, this shows that $\Ceh$ is nonempty on the non-uniform grid if and only if the endpoint masses are equal. We take $\hat w_1=M_1^\dagger\hat f_1$. Any other solution differs by a multiple of $H_t\mathbf1_{n_t}$, which is annihilated by $D_t^T$ and therefore gives the same correction in \eqref{eq:nu_correction}. The pseudoinverse of this single $n_t\times n_t$ matrix is computed once.

Algorithm~\ref{alg:proj_Ceh_nu} summarizes the projection. The modal vectors $\hat f_\ell,\hat w_\ell\in\R^{n_t}$ have the same meaning as in Algorithm~\ref{alg:proj_Ceh_etd}, and $\tilde\Phi_j$ is applied through its spatial DCT representation.

\begin{algorithm}[tbp]
\caption{ETD projection on a non-uniform temporal grid ($d=1$)}
\label{alg:proj_Ceh_nu}
\begin{algorithmic}[1]
\REQUIRE $x=(q,b)^T\in X$; precomputed $\theta_{\ell,j},\phi_{\ell,j}$, $M_1^\dagger$, and Thomas factors of $M_\ell$ for $\ell=2,\ldots,n_x$.
\ENSURE $x_{\mathrm{out}}=\proj_{\Ceh}(x)$ in the inner product \eqref{eq:nu_inner_products}.
\STATE $\hat f_\ell\gets D_{t,\ell}\hat q_\ell+\Phi_{t,\ell}\hat g_\ell-\hat c_\ell$ for $\ell=1,\ldots,n_x$, where $\hat q_{\cdot,j}=T_xq_j$ and $\hat g_{\cdot,j-1/2}=T_xD_xb_{j-1/2}$.
\STATE $\hat w_1\gets M_1^\dagger\hat f_1$.
\STATE \textbf{Batched over all spatial modes $\ell=2,\ldots,n_x$:}
\STATE \quad Solve $M_\ell\hat w_\ell=\hat f_\ell$ using the precomputed Thomas factors.
\STATE $\hat q_\ell\gets\hat q_\ell-\overline H_t^{-1}D_{t,\ell}^T\hat w_\ell$ for $\ell=1,\ldots,n_x$;\quad $(q_{\mathrm{out}})_j\gets T_x^T\hat q_{\cdot,j}$ for $1\leq j<n_t$.
\STATE $(b_{\mathrm{out}})_{j-1/2}\gets b_{j-1/2}-\Delta t_j^{-1}D_x^T\tilde\Phi_jT_x^T\hat w_{\cdot,j}$ for $1\leq j\leq n_t$.
\RETURN $x_{\mathrm{out}}=(q_{\mathrm{out}},b_{\mathrm{out}})^T$.
\end{algorithmic}
\end{algorithm}

\section{Feasibility of the discrete PDE constraints}
\label{appendix:ot_feasibility}

\begin{proposition}\label{prop:ot_feasibility}
Let $\mathcal L$ be the uniform-grid space--time divergence in \eqref{eq:prelim_spacetime_operators}. Then the set $\mathcal C_h$ in \eqref{eq:divFree_discrete} is nonempty if and only if
\[
 \Delta V\sum_{\ell=1}^{N_x}\mu_\ell
 =\Delta V\sum_{\ell=1}^{N_x}\nu_\ell.
\]
\end{proposition}
\begin{proof}
Let $\mathbf1_n\in\R^n$ denote the vector of all ones. Since all space--time inner products have the same scalar weight, $\mathcal L^*$ is represented by $\mathcal L^T$. For $v\in\R^{N_c}$, the block form of $\mathcal L$ gives
\[
 \|\mathcal L^Tv\|_2^2
 =\|(D_t^T\otimes I_{N_x})v\|_2^2
   +\sum_{i=1}^d\|(I_{n_t}\otimes\mathcal D_i^T)v\|_2^2.
\]
Thus $v\in\ker\mathcal L^T$ if and only if every temporal and spatial difference of $v$ is zero. The Cartesian grid is connected, so $v$ must be constant. Conversely, all these differences vanish on a constant vector. Hence
\[
 \ker\mathcal L^T=\operatorname{span}\{\mathbf1_{N_c}\}.
\]
The equation $\mathcal Lx=c$ has a solution if and only if $c\in\operatorname{range}\mathcal L=(\ker\mathcal L^T)^\perp$. Since
\[
 \mathbf1_{N_c}^Tc
 =\frac1{\Delta t}\left(\sum_{\ell=1}^{N_x}\mu_\ell
                       -\sum_{\ell=1}^{N_x}\nu_\ell\right),
\]
this is equivalent to equality of the endpoint masses.
\end{proof}

\begin{proposition}\label{prop:etd_feasibility}
For $\eps\geq0$, the ETD admissible set $\Ceh$ in \eqref{eq:SB_constriantDiscrete} is nonempty if and only if the endpoint densities have equal discrete mass.
\end{proposition}
\begin{proof}
Proceed in a similar fashion to Proposition~\ref{prop:ot_feasibility}. Write $v\in\R^{N_c}$ as temporal blocks $v_j\in\R^{N_x}$. If $v\in\ker\Le^T$, the momentum blocks of the adjoint imply
\[
 \mathcal D_i^T\tilde\Phi v_j=0
 \qquad\text{for all }i=1,\ldots,d\text{ and }j=1,\ldots,n_t.
\]
The joint kernel of the spatial differences is $\operatorname{span}\{\mathbf1_{N_x}\}$. Also, $\tilde\Phi$ is invertible because each $\phi_\ell>0$, and $\tilde\Phi\mathbf1_{N_x}=\mathbf1_{N_x}$. Hence $v_j=a_j\mathbf1_{N_x}$ for some scalars $a_j$. The density block of the adjoint then gives
\[
 v_j-\tilde{\Theta} v_{j+1}=0,\qquad j=1,\ldots,n_t-1.
\]
Since $\tilde{\Theta}\mathbf1_{N_x}=\mathbf1_{N_x}$, all the $a_j$ are equal. Conversely, the constant space--time vector belongs to $\ker\Le^T$, so
\[
 \ker\Le^T=\operatorname{span}\{\mathbf1_{N_c}\}.
\]
Finally, symmetry and constant preservation give
\[
 \mathbf1_{N_c}^Tc_\eps
 =\frac1{\Delta t}\bigl(\mathbf1_{N_x}^T\tilde{\Theta}\mu-\mathbf1_{N_x}^T\nu\bigr)
 =\frac1{\Delta t}\bigl(\mathbf1_{N_x}^T\mu-\mathbf1_{N_x}^T\nu\bigr).
\]
Thus $c_\eps\in\operatorname{range}\Le$ if and only if the endpoint masses agree.
\end{proof}

\section{Convexity and closedness of the discrete kinetic energy}
\label{appendix:kinetic_convexity}

\begin{proposition}\label{prop:Jh_closed_proper_convex}
Let $N_c$ be the number of collocated space--time cells and let $\omega_\ell>0$ for $\ell=1,\ldots,N_c$. The functional
\begin{equation}
  \Jh(\rho,m)=\sum_{\ell=1}^{N_c}\omega_\ell\J(\rho_\ell,m_\ell),
  \qquad (\rho,m)\in\R^{N_c}\times(\R^{N_c})^d,
\end{equation}
where $m_\ell\in\R^d$ and $\J$ is the extended-valued kinetic energy density, is proper, convex, and closed. In particular, this holds for \eqref{eq:prelim_discrete_action}.
\end{proposition}

\begin{proof}
First observe that, for every $(a,p)\in\R\times\R^d$,
\begin{equation}\label{eq:kinetic_supremum}
  \J(a,p)=\sup_{u\in\R^d}
  \left\{p^Tu-\frac{a}{2}\|u\|_2^2\right\}.
\end{equation}
For $a>0$, completing the square gives the maximum $\|p\|_2^2/(2a)$ at $u=p/a$. For $a=0$ the supremum equals zero when $p=0$ and $+\infty$ otherwise. For $a<0$ the positive quadratic term makes the supremum $+\infty$. Thus \eqref{eq:kinetic_supremum} agrees with the definition of $\J$, including its values at vacuum and at negative densities. As a supremum of continuous affine functions of $(a,p)$, $\J$ is convex and lower semicontinuous. It is also nonnegative and satisfies $\J(0,0)=0$.

Each cell evaluation $(\rho,m)\mapsto(\rho_\ell,m_\ell)$ is linear and continuous. Convexity of $\Jh$ therefore follows by summing the convexity inequalities for $\J$ with positive weights. For any sequence $(\rho^{(k)},m^{(k)})\to(\rho,m)$, lower semicontinuity and nonnegativity of the summands give
\begin{align*}
  \Jh(\rho,m)
  &\leq \sum_{\ell=1}^{N_c}\omega_\ell
       \liminf_{k\to\infty}\J(\rho_\ell^{(k)},m_\ell^{(k)})\\
  &\leq \liminf_{k\to\infty}
       \sum_{\ell=1}^{N_c}\omega_\ell\J(\rho_\ell^{(k)},m_\ell^{(k)})
   =\liminf_{k\to\infty}\Jh(\rho^{(k)},m^{(k)}).
\end{align*}
Hence $\Jh$ is lower semicontinuous, or equivalently has a closed epigraph. Finally, $\Jh\geq0$ and $\Jh(0,0)=0$, so it never takes the value $-\infty$ and is not identically $+\infty$. Thus $\Jh$ is proper.
\end{proof}

\section{Mass conservation of the ETD scheme}
\label{appendix:etd_mass_conservation}

\begin{proof}[Proof of Proposition~\ref{prop:etd_mass_conservation}]
The constant spatial mode has eigenvalue $\lambda_1=0$, so \eqref{eq:etd_coefficients} gives $\theta_1=\phi_1=1$. Since $\tilde{\Theta}$ and $\tilde\Phi$ are symmetric, their DCT representations imply
\[
 \mathbf1_{N_x}^T\tilde{\Theta}=\mathbf1_{N_x}^T,
 \qquad \mathbf1_{N_x}^T\tilde\Phi=\mathbf1_{N_x}^T.
\]
The zero normal momentum condition gives $\mathbf1_{N_x}^T\mathcal D_i=0$ for every spatial direction $i$. Multiplying \eqref{eq:etd_physical_update} by $\mathbf1_{N_x}^T$ therefore yields
\[
 \mathbf1_{N_x}^Tq_{j+1}
 =\mathbf1_{N_x}^Tq_j-\Delta t\,\mathbf1_{N_x}^Tg_{j+1/2}
 =\mathbf1_{N_x}^Tq_j.
\]
Multiplication by the spatial cell volume $\Delta V$ proves conservation of discrete total mass.
\end{proof}

\bibliographystyle{plain}
\bibliography{references,references_numerics,references_astra}

\end{document}